\documentclass[reqno]{amsart}
\usepackage{amsmath,amsthm,enumerate}
\usepackage{unicode-math}
\usepackage{needspace}

\usepackage{cite}
\usepackage[hidelinks,bookmarksnumbered]{hyperref}
\hypersetup{pdftitle={Projective covers and Cartan invariants for generalized restricted representations of D(n)},
 pdfauthor={Tian-Xue Dai, Yilin Zhou}}

\makeatletter
\@namedef{subjclassname@2020}{\textup{2020} Mathematics Subject Classification}
\makeatother

\theoremstyle{plain}
\newtheorem{thm}{Theorem}[section]
\newtheorem{lem}[thm]{Lemma}
\newtheorem{cor}[thm]{Corollary}
\newtheorem{pro}[thm]{Proposition}

\theoremstyle{definition}
\newtheorem{example}[thm]{Example}
\newtheorem{defn}[thm]{Definition}
\newtheorem{remark}[thm]{Remark}
\newtheorem{notation}[thm]{Notation}

\renewcommand{\ge}{\geqslant}
\renewcommand{\le}{\leqslant}
\newcommand{\Dn}{\mathcal D(n)}
\newcommand{\FF}{\mathbb F}
\newcommand{\Fp}{\mathbb F_p}
\newcommand{\g}{\mathfrak g}
\newcommand{\Z}{\mathbb Z}
\newcommand{\ev}{\mathrm{ev}}
\newcommand{\tot}{\mathrm{tot}}
\DeclareMathOperator{\ch}{ch}
\DeclareMathOperator{\Hom}{Hom}
\DeclareMathOperator{\End}{End}
\DeclareMathOperator{\hd}{hd}
\DeclareMathOperator{\rad}{rad}

\numberwithin{equation}{section}
\begin{document}

\title[Projective covers for $\Dn$]
{Projective covers and Cartan invariants for\\
generalized restricted representations of $\Dn$}

\author{YILIN ZHOU}
\address{School of Mathematics, Northwest University, Xi'an, 710127, Shaanxi, P.R. China}
\email{zhou990619@163.com}

\author{TIAN-XUE DAI}
\address{Department of Mathematics, Shanghai Maritime University, Shanghai, 201306, China.}
\email{dtx10723@163.com}


\begin{abstract}\label{abs:summary}
Let $\FF$ be an algebraically closed field of characteristic $p>3$
and put $q=p^n$, where $n\ge1$. We construct all projective
indecomposable modules in the category of generalized restricted
representations of the Lie superalgebra $\Dn$ and compute the
Cartan invariants. The typical covers arise by opposite induction
up to parity. At the two atypical weights, cyclic presentations
realize the covers as nonsplit extensions of opposite induced
modules. For $\lambda,\mu\in\Fp$, the ordinary composition
multiplicity of $L_0(\mu)$ in the projective cover of $L_0(\lambda)$
is $(2^{q-2}q^{q-3}/p)m_\lambda m_\mu$, where $m_\nu=2$ for
$\nu\in\{0,-1/2\}$ and $m_\nu=1$ otherwise. The two parities
contribute equally. The ordinary and parity-sensitive Cartan
matrices have rank one over $\mathbb Q$. We compute the graded
Kac multiplicities in each central layer and show that passage
to a second central reduction multiplies both matrices by
$(p/q)^{q-2}$. Over either algebra, every indecomposable
projective $P$ contains graded submodules $U_\ell$ indexed by
$\ell\in\mathbb P^1(\FF)$. In each of the families $U_\ell$
and $P/U_\ell$, the modules are indecomposable, have the same
graded composition multiplicities and remain pairwise
nonisomorphic as ordinary modules. The opposite induced modules
of weights $0$ and $1/2$ admit no Kac filtration. Their second
syzygies are the original modules shifted by $-2q$. Both modules
have least period two after the integer grading is forgotten.
\end{abstract}
\maketitle

\section{Introduction}\label{sec:intro}

Let $\FF$ be an algebraically closed field of characteristic $p>3$,
let $n\ge1$ and put $q=p^n$. For each simple generalized restricted
module $L_0(\lambda)$ of the Lie superalgebra $\g=\Dn$, we construct
its projective cover $P_0(\lambda)$ and determine the multiplicity
of every simple module $L_0(\mu)$ in a composition series of
$P_0(\lambda)$.

Shu developed generalized restriction for graded Lie algebras of
Cartan type \cite{Shu} and applied it to the Zassenhaus algebra
\cite{ShuZ}. Yao, Shu and Li \cite{YSL} studied the generalized
restricted simple modules and the simplicity of Kac modules for
the Zassenhaus superalgebra $\mathcal Z(n)$, which contains
$\Dn$ by \cite[Proposition 2.6]{YZ}. We use the generalized
restricted structure of Yao and Zhou \cite[Section 2.4, p.~109]{YZ}
and write $A=U_0(\g)$ in their notation. The subscript refers
to the $p$-character $\chi=0$ of height $-1$.

Yao and Zhou \cite[Theorem 3.5 and Corollary 3.6, pp.~115--116]{YZ}
classified the simple modules $L_0(\lambda)$ and determined the
structure of the Kac modules $K_0(\lambda)$, $\lambda\in\Lambda_0=\Fp$.
Each $K_0(\lambda)$ has simple head $L_0(\lambda)$ and is reducible
precisely at the atypical weights $0$ and $-1/2$. We take the
highest vector of $L_0(\lambda)$ to be even. With even morphisms,
$L_0(\mu)$ and its parity change $\Pi L_0(\mu)$ are counted
separately. Their multiplicities in $P_0(\lambda)$ sum to the
ordinary Cartan invariant $[P_0(\lambda):L_0(\mu)]_{\tot}$.

Put $D=2^{q-1}q^{q-2}$ and $M=D/(2pq)$. Let $m_\lambda=1$ for
typical $\lambda$ and $m_\lambda=2$ for atypical $\lambda$.
Theorems~\ref{thm:covers} and~\ref{thm:cartan} give
\[
\begin{aligned}
 \dim P_0(\lambda)&=Dm_\lambda,\\
 [P_0(\lambda):L_0(\mu)]_{\tot}&=Mm_\lambda m_\mu,\\
 [P_0(\lambda):L_0(\mu)]_{\ev}
  &=[P_0(\lambda):\Pi L_0(\mu)]_{\ev}
    =\tfrac{M}{2}m_\lambda m_\mu .
\end{aligned}
\]
The ordinary and parity-sensitive Cartan matrices have rank one
over $\mathbb Q$. Both module categories have a single block.
Here a block is an indecomposable direct factor of the category.

The factor $m_\lambda$ counts the opposite induced factors of
$P_0(\lambda)$ (Proposition~\ref{pro:reciprocity}). Let $W_0(\eta)$
denote the opposite induction of the even line of weight $\eta$
as in \eqref{eq:induction}. For typical $\lambda$, the cover is
$\Pi W_0(\lambda+1/2)$. At each atypical weight, the two factors
form a nonsplit extension (Proposition~\ref{pro:exceptional}).
For $\lambda=-1/2$ the kernel of the projection onto $W_0(1/2)$
is generated by $z_{-1}v$, where $v$ is the cyclic generator
of $P_0(-1/2)$. In the cover $P_0(0)$ of the trivial module,
the cyclic generator $\tilde v$ satisfies $y_0\tilde v=0$
and
\[
 z_{-1}\tilde v=4y_{q-2}y_1y_{-1}^{q-1}z_{-1}\tilde v.
\]
The element $4y_{-1}^{q-1}z_{-1}\tilde v$ generates the kernel of the
surjection onto $W_0(0)$. The coefficient $4$ is determined by
\eqref{eq:quarter}. Reversing the order of $y_{q-2}y_1$ and
$y_{-1}^{q-1}$ makes this kernel zero (Remark~\ref{rem:order}).

The factor $m_\mu$ counts the occurrences of $L_0(\mu)$, up to
parity, among the composition factors of all $K_0(\nu)$,
$\nu\in\Fp$ (Proposition~\ref{pro:strings}). For $x=z_{-1}$, each
Kac module is free of rank one over $\FF[x]/(x^{2q})$. A homogeneous basis of
$P_0(\lambda)$ over this algebra determines the degrees of the
highest vectors in a Kac filtration (Proposition~\ref{pro:flags}).
For every $\nu\in\Fp$, the factors $K_0(\nu)$ and $\Pi K_0(\nu)$
each occur $Mm_\lambda/2$ times (Theorem~\ref{thm:count}).

The even part of $\g$ is the Zassenhaus algebra $W(1,n)$.
For restricted representations of $W(1,1)$, Feldvoss and Nakano
\cite[Section 2.2, Theorems A and B]{FN} relate the Cartan
invariants to opposite induction. They attribute the numerical
formulas in their Theorem A to Nakano
\cite[Proposition 3.3.1]{NP}. Shu and Jiang \cite{SJ} study
Cartan invariants and blocks of $W(1,n)$ by reduction to $W(1,1)$
and $\mathfrak{sl}_2$. Holmes and Nakano
\cite[Theorem 2.3, Corollary 2.4 and Section 3]{HNblock}
use a classical subalgebra to compare blocks for graded Lie
algebras of Cartan type.

Shu and Zhang \cite[Section 3, Proposition 3.7, pp.~667--668]{SZ}
use induction and coinduction to obtain a reciprocity formula
for the Witt superalgebra $W(n)$.
Their calculation of Cartan invariants appears in
\cite[Proposition 3.8]{SZ}. Yao and Shu \cite{YS} determine
the blocks in the restricted case. Duan and Xie \cite{DX} compute
Cartan invariants for $p$-characters of height at most one.
For $\Dn$, the relation $2x^2=y_{-1}$ reduces the negative
string to powers of the odd element $x$. We use the triangular
decomposition of Holmes and Nakano
\cite[Corollary 4.3 and Theorems 4.4--4.5]{HN} and the ordering
and splitting results of Bellamy and Thiel for graded standard
filtrations \cite[Corollary 4.16(a) and Lemmas 4.18--4.19]{BT}.

Tang and Tang \cite[Section 2.3, (2.4)--(2.5)]{TT} identify
$y_i,z_i$ with $E_i,Y_{i+1}$ in the contact presentation.
We compare $A$ with a second central reduction $A'$.
In the notation of \cite[(2.9) and (2.7)]{TT}, $A$ and $A'$
are $\widehat U_0(\g)$ and $U_0(\g)$, respectively.
For $i>0$, the power relation for $y_i$ has leading term $y_i^q$
in $A$ and $y_i^p$ in $A'$. Inflation along $A\to A'$ identifies
the simple modules and the Kac modules
\cite[Proposition 2.3 and Lemma 2.4, p.~8]{TT}.

At maximal height $q-1$, Tang and Tang use the inverse of
$y_{q-2}$ to compare projective covers \cite[Lemma 6.1, p.~28]{TT}.
They obtain the length factor $(q/p)^{q-2}$ and prove that the
indecomposable projectives over the larger algebra are not
uniserial for $n>1$
\cite[Theorem 6.3 and Corollary 6.4, pp.~29--30]{TT}.
In the generalized restricted case $y_{q-2}^q=0$. The comparison
at height $-1$ uses the cyclic presentations of the covers and
their freeness over the central subalgebra $R$ of
Proposition~\ref{pro:base}.

Let $\mathfrak m$ be the maximal ideal of $R$. Theorem~\ref{thm:descent}
identifies the projective cover of $L_0(\lambda)$ over $A'$ with
$P'_0(\lambda)=P_0(\lambda)/\mathfrak mP_0(\lambda)$. The two
atypical extensions remain nonsplit after reduction. The factor
$s=(q/p)^{q-2}$ governs both dimensions and multiplicities.
Theorems~\ref{thm:descent} and~\ref{thm:comparison} give
\[
\begin{aligned}
 \dim P_0(\lambda)&=s\dim P'_0(\lambda),\\
 [P_0(\lambda):L_0(\mu)]_{\tot}
 &=s[P'_0(\lambda):L_0(\mu)]_{\tot}.
\end{aligned}
\]
Here $s=\dim R$ is unbounded as $n$ increases.
By Lemma~\ref{lem:layers}, the $j$th central layer of
$P_0(\lambda)$ is isomorphic as a graded $A'$-module to
\[
 (\mathfrak m^j/\mathfrak m^{j+1})\otimes_{\FF}P'_0(\lambda).
\]
Theorem~\ref{thm:comparison} determines the Kac multiplicities in
each layer by the degrees of the highest vectors.

Induction in stages gives a second calculation of the Cartan
invariants (Proposition~\ref{pro:stages}). It pairs a string of
length $2q$ with one of length $2q$ over $A$ or $2p$ over $A'$.
For $n=1$ the two algebras coincide. In this case we verify the
hypotheses of Ou's restricted criterion
\cite[Proposition 2.3 and Corollary 2.5]{Ou} for
$\mathfrak{osp}(1|2)\subset\mathcal D(1)$ and obtain separate
counts for the two parities.

For a cover $P$ over either algebra, place the highest vector
of its head in degree zero. Let $P^{\ge r}$ be generated by the
components of degrees at least $r$.
The quotient $P^{\ge r}/P^{\ge r+1}$ is a direct sum of copies
of a single graded Kac module. Corollary~\ref{cor:width}
determines the first degree in which a summand occurs more than
once. The number of copies in degree $(q-3)(q-1)$ is at least
$3^h2^{k-h}$, where $k=(q-3)/2$ and $h=\lfloor k/2\rfloor$.

The space $(P/P^{\ge9})_8$ contains a two-dimensional subspace
on which every graded endomorphism of $P$ acts by a scalar
(Lemma~\ref{lem:plane}). Its lines determine submodules
$U_\ell\subset P$ indexed by $\ell\in\mathbb P^1(\FF)$.
Theorem~\ref{thm:lines} proves that the submodules $U_\ell$ are
pairwise nonisomorphic, as are the quotients $P/U_\ell$, even
after forgetting both gradings. The modules in each family are
indecomposable and have the same graded composition multiplicities.
For $p=q=5$ and a fixed typical head, the quotients in this
family all have dimension $80$ (Example~\ref{ex:linefive}).

The kernels in the atypical presentations determine the minimal
projective resolutions of $W_0(0)$ and $W_0(1/2)$ and of their
central reductions. Up to parity, these are precisely the opposite
induced modules that admit no Kac filtration. Their graded classes
are nonnegative integral combinations of shifted Kac classes
(Proposition~\ref{pro:gradedclass}). The first syzygy exchanges
the two weights and reverses parity, with degree shifts $1-2q$
at weight $0$ and $-1$ at weight $1/2$. The least period is two
after the integer grading is forgotten (Theorem~\ref{thm:period}).

Sections~\ref{sec:prelim} and~\ref{sec:characters} give the
triangular decomposition and the simple characters.
Sections~\ref{sec:projectives} and~\ref{sec:cartan} construct
the covers and compute the Cartan invariants.
Section~\ref{sec:comparison} compares the two reductions.
Sections~\ref{sec:families} and~\ref{sec:syzygies} describe the
submodule and quotient families and the minimal resolutions,
respectively.\label{end:intro}

\section{Preliminaries}\label{sec:prelim}

\begin{defn}\label{def:algebra}
Let $\g=\Dn$ have even basis $y_i$ and odd basis $z_i$, where
$-1\le i\le q-2$. In the notation of \cite[Definition 2.1, pp.~105--106]{YZ},
the brackets, with the even coefficient expanded by Pascal's identity, are
\begin{equation}\label{eq:brackets}
\begin{aligned}
 {}[y_i,y_j]&=\left(\binom{i+j+1}{j}-\binom{i+j+1}{i}\right)y_{i+j},\\
 [y_i,z_j]&=\left(\binom{i+j+1}{j}-\tfrac12\binom{i+j+1}{i}\right)z_{i+j},\\
 [z_i,z_j]&=\binom{i+j+2}{i+1}y_{i+j+1}.
\end{aligned}
\end{equation}
A term with index outside this range is zero before evaluation
of its coefficient. For a nonnegative upper index, a binomial
coefficient with lower index out of range is zero. We reduce
integer binomial coefficients in $\FF$. In particular, $[y_{-1},y_0]=y_{-1}$.
For these formulas see also
\cite[formulas (2.1.1)--(2.1.3), p.~5]{Zhou}.
Put $c=2q-1$.
Following \cite[Section 2.4]{YZ}, we define the index filtration for
$i\ge-1$ by $\g_i=\operatorname{span}_{\FF}\{y_j,z_j:j\ge i\}$.
Extend $\chi\in\g_{\bar0}^*$ by zero on the odd part and set
$\operatorname{ht}(\chi)=\min\{i\ge-1:\chi(\g_i)=0\}$.

For the ordered even basis $(y_{-1},y_0,\ldots,y_{q-2})$, take
$\mathbf s=(n,1,n,\ldots,n)$ and the generalized restricted map
$\varphi_{\mathbf s}$ of \cite[Definition 2.4 and Section 2.4]{YZ}.
This map fixes $y_0$ and vanishes on the other basis elements.
Its defining identity on $\g$ is
$(\operatorname{ad} y_i)^{p^{s_i}}=\operatorname{ad}(\varphi_{\mathbf s}(y_i))$.
At zero $p$-character the generalized restricted enveloping algebra is
\begin{equation}\label{eq:quotient}
 A=U_0(\g)=U(\g)/(y_0^p-y_0,\ y_i^q\ (i\ne0)).
\end{equation}
\end{defn}

\begin{lem}\label{lem:grading}
The brackets in Definition~\ref{def:algebra} satisfy the stated
generalized restriction identity. The auxiliary degrees of
\cite[Section 2.3, (2.5)]{TT}, namely
$\deg y_i=2i$ and $\deg z_i=2i+1$, define a grading on $A$.
For $0\ne v\in A_d$, we have $[y_0,v]=(d/2)v$, and its parity is $d\bmod 2$.\label{end:lem:grading}
\end{lem}
\begin{proof}\label{pf:grading}
Write $\g_{[d]}$ for the homogeneous component of auxiliary
degree $d$. Then $\g_{[0]}=\FF y_0$, and the index filtration
satisfies $\g_0=\bigoplus_{d\ge0}\g_{[d]}$. To verify the brackets
at the boundaries, we use the realization in
\cite[Proposition 2.6, p.~109]{YZ}. Let $x^{(r)}$ denote the divided
powers for $0\le r<q$, with $x^{(0)}=1$ and
$x^{(r)}x^{(s)}=\binom{r+s}{r}x^{(r+s)}$ whenever the sum is in range.
All other products vanish. The multinomial identity gives associativity.
Set $x^{(-1)}=0$. By Pascal's identity, the even operator
$D_x x^{(r)}=x^{(r-1)}$ is a derivation. For $r+s=q$, the two terms
in the product rule cancel since $\binom qr=0$ in $\FF$ for $0<r<q$,
as follows from $(1+T)^q=1+T^q$. For $r+s>q$, both terms vanish.

Adjoin an odd exterior variable $\xi$. Following
\cite[Section 2.3]{YZ}, write $D_x$ for the even derivation $D$
and $\partial$ for the odd derivative with respect to $\xi$.
For a divided power polynomial $f$, put $f'=D_x f$ and define
\[
 Y_f=fD_x+\tfrac12 f'\xi\partial,\qquad
 Z_f=\tfrac1{\sqrt2}f(\xi D_x+\partial).
\]
Their actions on $v+\xi w$ are
\[
 Y_f(v+\xi w)=fv'+\xi(fw'+f'w/2),\qquad
 Z_f(v+\xi w)=\frac{fw+\xi fv'}{\sqrt2}.
\]
Fix $\sqrt 2$ in $\FF$ and identify $v+\xi w$ with the
column $(v,w)^{\mathsf t}$. For this calculation put $D=D_x$ and
use $f$ also for multiplication by $f$. Then $Df=fD+f'$,
$Y_f=\operatorname{diag}(fD,fD+f'/2)$ and
$\sqrt2 Z_f=\left(\begin{smallmatrix}0&f\\ fD&0\end{smallmatrix}\right)$.
The first diagonal entry of the even commutator is
$(fg'-gf')D$. The second has the additional term
$[fD,g'/2]+[f'/2,gD]=(fg''-gf'')/2$. The off-diagonal entries
of the mixed commutator, multiplied by $\sqrt2$, are
\[
\begin{aligned}
 fDg-g(fD+f'/2)&=fg'-gf'/2,\\
 (fD+f'/2)gD-gDfD&=(fg'-gf'/2)D .
\end{aligned}
\]
The odd anticommutator has diagonal entries
$(fgD+gfD)/2$ and $(fDg+gDf)/2=fgD+(fg)'/2$.
Hence
\[
 [Y_f,Y_g]=Y_{fg'-gf'},\qquad
 [Y_f,Z_g]=Z_{fg'-f'g/2},\qquad [Z_f,Z_g]=Y_{fg}.
\]
Set $f=x^{(i+1)}$, $g=x^{(j+1)}$, $y_i=Y_f$ and $z_j=Z_g$.
Omit powers outside the prescribed range. In $fg'$ the coefficient
of $x^{(i+j+1)}$ is $\binom{i+j+1}{j}$, and in $f'g$ it is
$\binom{i+j+1}{i}$. In $fg$ the coefficient is $\binom{i+j+2}{i+1}$
in degree $i+j+2$. This proves \eqref{eq:brackets}, since the
corresponding derivative vanishes when an index is $-1$.
Evaluating the even operators on $x^{(1)}$ and the odd operators
on $\xi$ proves linear independence.
For $i+j\ge0$, Pascal's identity cancels the equal terms
$\binom{i+j}{j}$ and $\binom{i+j}{i}$ in the even bracket,
recovering the original coefficient
$\binom{i+j}{j-1}-\binom{i+j}{i-1}$.

At the lower boundary, $[y_{-1},y_{-1}]=[y_{-1},z_{-1}]=0$,
$[z_{-1},z_{-1}]=y_{-1}$ and $[y_{-1},y_0]=y_{-1}$.
The remaining lowering relations are
\begin{equation}\label{eq:lower}
\begin{aligned}
 {}[y_{-1},y_i]&=y_{i-1},& [y_{-1},z_i]&=z_{i-1} &&(i\ge0),\\
 [y_i,z_{-1}]&=-z_{i-1}/2 && &&(i\ge0),\\
 [z_i,z_{-1}]&=y_i && &&(i\ge-1).
\end{aligned}
\end{equation}
All indices satisfy the original upper bound. In \eqref{eq:brackets}
the first two brackets vanish for $i+j>q-2$ and the third for
$i+j+1>q-2$. The odd square relation gives $y_{-1}=2z_{-1}^2$ in $U(\g)$.
For all admissible indices, $[y_0,y_i]=iy_i$ and $[y_0,z_i]=(i+1/2)z_i$.

Degrees add under the bracket. In particular, the bracket of two
odd basis elements has degree $2(i+j+1)$. The relations in \eqref{eq:quotient} are homogeneous.
For a word $a_1\cdots a_m$ of degrees $d_1,\ldots,d_m$, the
ordinary Leibniz rule for the even derivation $\operatorname{ad}y_0$
gives the eigenvalue $\sum_j d_j/2$. The word has parity $\sum_j d_j\bmod 2$.
Both depend only on the total degree. On $\g$,
$\operatorname{ad} y_{-1}$ lowers indices, so its $q$th power vanishes.
Each $\operatorname{ad}y_i$ with $i>0$ raises the degree by at least two.
Its $q$th power vanishes since $-2+2q>2q-3$, the highest degree.
The eigenvalues of $\operatorname{ad} y_0$ lie in $\Fp$, whence
$(\operatorname{ad} y_0)^p=\operatorname{ad} y_0$. These identities
hold on both parity components. The zero character has height $-1$.
The filtration term $\g_0$ is the sum of the nonnegative components.
Its degree-zero part is $\FF y_0$, and the even subalgebra
$\g_{\bar0}$ also contains $y_{-1}$.\label{end:pf:grading}
\end{proof}

\begin{lem}\label{lem:pbw}
Consider the decomposition $\g_0=\mathfrak h\oplus\mathfrak n$ of
\cite[Section 2.5, p.~109]{YZ}, where $\mathfrak h=\FF y_0$ and
\[
 \mathfrak n=\operatorname{span}_{\FF}
   \{y_i,z_j:1\le i\le q-2,\ 0\le j\le q-2\}.
\]
Put $N=U_0(\mathfrak n)$, $H=U_0(\mathfrak h)$ and let $U_-$ denote
the subalgebra generated by $z_{-1}$. All subalgebras contain $1$.
Then
\[
 H=\FF [y_0]/(y_0^p-y_0),\quad U_-=\FF [z_{-1}]/(z_{-1}^{2q}),\quad
 \dim N=D,\quad \dim A=2pqD .
\]
Multiplication identifies $A$, as a vector space, with the tensor
product of $N,H,U_-$ in any order. The algebra $A$ is free as a left
and as a right module over each of $B^+=U_0(\g_0)=NH$, $B^-=U_-H$ and $U_-$.\label{end:lem:pbw}
\end{lem}
\begin{proof}\label{pf:pbw}
Fix an order on the homogeneous basis. To account for the odd
powers, we recall the reduction argument for the
Poincar\'e--Birkhoff--Witt basis. For the analogous argument with
central elements and different power bounds, see
\cite[Section 2.4, (2.8)]{TT}. Write $\bar u$ for the parity of $u$
and put $s_{uv}=(-1)^{\bar u\bar v}$. Replace $uv$ for $u>v$ by
$s_{uv}vu+[u,v]$ and $u^2$ for odd $u$ by $[u,u]/2$.
Length and inversion number decrease lexicographically. Disjoint reductions
commute. For $u>v>w$, both reductions of $uvw$ have the same cubic
term. Their lower terms are
\[
\begin{aligned}
 &[u,v]w+s_{uv}v[u,w]+s_{uv}s_{uw}[v,w]u,\\
 &u[v,w]+s_{vw}[u,w]v+s_{vw}s_{uw}w[u,v].
\end{aligned}
\]
Their difference reduces to
$[[u,v],w]+s_{uv}[v,[u,w]]-[u,[v,w]]$.
For $uuw$ with $u$ odd, reducing the square first gives $[u,u]w/2$.
Moving $w$ first gives $w[u,u]/2+s_{uw}[u,w]u+u[u,w]$.
The last two terms sum to $[u,[u,w]]$ since
$(-1)^{\bar u(\bar u+\bar w)}=-s_{uw}$.
For $uvv$ with $v$ odd, moving $u$ first gives
$[v,v]u/2+s_{uv}v[u,v]+[u,v]v$, and reducing the square first gives
$u[v,v]/2$. The two reductions of $uuu$ for odd $u$ give $[u,u]u/2$
and $u[u,u]/2$. The three differences reduce to
\[
 \tfrac12[[u,u],w]-[u,[u,w]],\quad
 [[u,v],v]-\tfrac12[u,[v,v]],\quad
 \tfrac12[[u,u],u],
\]
respectively. Each difference vanishes by the super Jacobi identity
since $p>3$. Induction on the reduction order gives a unique
normal form. The normal form map annihilates the defining relations
in every word and fixes the ordered monomials with odd exponents
at most one. These monomials therefore form a basis of $U(\g)$.

For even $y$, left and right multiplication commute. Raising their
difference to the $p^s$th power gives
$[y^{p^s},v]=(\operatorname{ad}y)^{p^s}v$.
By Lemma~\ref{lem:grading}, the relations in \eqref{eq:quotient}
are central. Their leading terms in the filtration by word length
are powers of the even generators. Multiply monomials in these
central elements by PBW words with $y_0$-exponent below $p$ and
other even exponents below $q$. Write $b_0=p$, $b_i=q$ for $i\ne0$ and
$C_i=y_i^{b_i}-\delta_{i0}y_i$. For a PBW word with even exponents
$e_i=b_i d_i+r_i$, $0\le r_i<b_i$, multiply
$\prod_i C_i^{d_i}$ by the ordered word with even exponents $r_i$
and the original odd exponents. Reordering the leading term
introduces no sign, since the powers being moved are even.
Each bracket and each use of the linear term in $C_0$ shortens
the word. The original PBW word is thus the leading word with
coefficient one. Division with remainder recovers the product
uniquely, so induction on length shows that these products form
a basis. The defining ideal is spanned by the products containing
at least one central relation. The bounded words give a basis of $A$.

The positive and negative generators separately span Lie
subsuperalgebras, also after adjoining $y_0$ to either set.
Grouping the generators gives the corresponding PBW bases. The negative monomials $y_{-1}^j z_{-1}^\epsilon=2^j z_{-1}^{2j+\epsilon}$
with $0\le j<q$, $\epsilon=0,1$, give the stated description of $U_-$.
The $q-2$ positive even and $q-1$ positive odd generators give
$\dim N=q^{q-2}2^{q-1}$. The product bases in all six orders yield
the remaining dimension and freeness assertions.\label{end:pf:pbw}
\end{proof}

\begin{notation}\label{not:modules}
All modules are finite-dimensional left modules. Morphisms of
supermodules preserve parity. They need preserve integer degrees
only when specified to be graded. For a $\Z$-graded module, the
shift $V\langle r\rangle_d=V_{d-r}$ changes only the integer grading.
Inducing generators have degree zero unless otherwise specified.
A module is uniserial if its submodules are linearly ordered by
inclusion. We indicate explicitly when we forget parity.
The parity change $\Pi$ leaves the action unchanged. Ordinary
modules are modules over the underlying associative algebra.

By the parity-operator construction of
\cite[Section 2.4, p.~7]{TT}, the category of supermodules with
even morphisms is equivalent to the ordinary module category of
$A^\#=A\oplus A\sigma$, where $\sigma^2=1$ and
$\sigma v=(-1)^{\bar v}v\sigma$ for homogeneous $v$.
For the parity automorphism $\theta$, the multiplication
$(u\sigma^i)(v\sigma^j)=u\theta^i(v)\sigma^{i+j}$ is associative
since $\theta^2=1$. The eigenspaces of $\sigma$ for $1,-1$ recover
the parity grading since $p\ne2$. Commutation with $\sigma$
characterizes even maps among $A$-linear maps. The same construction applies to the
second reduction.

For $\eta\in\Lambda_0=\{r\in\FF:r^p-r=0\}=\Fp$, let
$y_0v_\eta=\eta v_\eta$ on the even line $\FF v_\eta$.
Extending the action by $\mathfrak n v_\eta=0$ gives the
$U_0(\g_0)$-module $L^0_0(\eta)$ of \cite[Sections 2.5--2.6]{YZ}.
For opposite induction, extend the same $H$-module to $B^-$ by
$y_{-1}v_\eta=z_{-1}v_\eta=0$. Set
\begin{equation}\label{eq:induction}
\begin{aligned}
 K_0(\lambda)&=U_0(\g)\otimes_{U_0(\g_0)} L^0_0(\lambda),
 &L_0(\lambda)&=\hd K_0(\lambda),\\
 W_0(\eta)&=A\otimes_{B^-}\FF v_\eta .
\end{aligned}
\end{equation}
The head is the quotient by the intersection of all maximal submodules.
We also write $v_\lambda$ for $1\otimes v_\lambda$ in $K_0(\lambda)$
and for its image in $L_0(\lambda)$. The highest vector of a Kac
factor is its standard inducing generator with the indicated degree
and parity shifts. A projective cover of $L_0(\lambda)$ is a
projective module $P_0(\lambda)$ mapping onto $L_0(\lambda)$ with
superfluous kernel, so no proper submodule maps onto $L_0(\lambda)$.
For a simple module $S$, the multiplicity $[V:S]_{\ev}$ counts
composition factors isomorphic to $S$ by an even map. Put
\begin{equation}\label{eq:parity}
 [V:S]_{\tot}=[V:S]_{\ev}+[V:\Pi S]_{\ev}.
\end{equation}
For a specified type of filtration, the same notation counts
successive factors. We prove their independence below.\label{end:not:modules}
\end{notation}

The Jordan--H\"older argument applies in both categories.
Induction on dimension gives a composition series for every
module. To compare two series for $V$, apply induction to their
penultimate terms if these coincide. If the penultimate terms
are distinct maximal submodules $U,W$, then $U+W=V$.
For $T=U\cap W$, the quotient maps induce $U/T\simeq V/W$ and
$W/T\simeq V/U$. A series for $T$ extends through either $U$ or $W$
with the same final two factors in reverse order. Induction on
$U$ and $W$ compares these extensions with the original series.
All maps are even in the supermodule case. Hence the simple
multiplicities are independent of the series. Pulling back a
series from a quotient and adjoining a series for the kernel
gives additivity in short exact sequences.

\section{Characters of simple supermodules}\label{sec:characters}

\begin{pro}\label{pro:strings}
Set $\ell_0=1$, $\ell_{-1/2}=c$ and $\ell_\lambda=2q$ for typical
$\lambda$. The vectors $z_{-1}^j v_\lambda$, $0\le j<\ell_\lambda$,
form a basis of the simple head $L_0(\lambda)$.
For typical $\lambda$, we have $K_0(\lambda)=L_0(\lambda)$.
At the atypical weights there are nonsplit exact sequences
\begin{equation}\label{eq:kac}
\begin{aligned}
 0&\longrightarrow\Pi L_0(0)\longrightarrow K_0(-1/2)
                 \longrightarrow L_0(-1/2)\longrightarrow0,\\
 0&\longrightarrow\Pi L_0(-1/2)\longrightarrow K_0(0)
                 \longrightarrow L_0(0)\longrightarrow0 .
\end{aligned}
\end{equation}
The $L_0(\lambda)$ form a complete set of representatives of the
ordinary simple modules up to isomorphism. With even morphisms,
the $L_0(\lambda)$ and their parity changes give all simple
supermodules without repetition.\label{end:pro:strings}
\end{pro}
\begin{proof}\label{pf:strings}
Yao and Zhou
\cite[Propositions 3.1--3.3, Theorem 3.5 and Corollary 3.6]{YZ}
classified the simple modules and determined their dimensions.
By \cite[Definition 3.4]{YZ}, a weight is typical if its Kac module
is simple and atypical otherwise.
The unique nonzero proper submodules of $K_0(-1/2)$ and $K_0(0)$
are a trivial line and the kernel of the trivial quotient, respectively.
Tang and Tang \cite[Theorem 3.2(i), (3.3)--(3.4), pp.~10--11]{TT}
give the parities in \eqref{eq:kac} and the corresponding map in
their (3.5). Under inflation along the central quotient, their
$Z_0(\lambda)$ identifies with $K_0(\lambda)$. This identification
sends the even inducing vector to $v_\lambda$ and preserves the
actions of $y_{-1}$ and $z_{-1}$. The following string argument uses
the power relations in \eqref{eq:quotient} and applies also to
ordinary submodules.

By Lemma~\ref{lem:pbw}, $K_0(\lambda)=U_-v_\lambda$ is the regular
$U_-$-module. Every ordinary submodule of $K_0(\lambda)$ is therefore
a tail $z_{-1}^s K_0(\lambda)$. In any nonzero ideal of $U_-$, an
element of least order $s$ is $z_{-1}^s$ times a unit.
A polynomial $a+g(z_{-1})$ with $a\ne0$ and $g(0)=0$ has inverse
$a^{-1}\sum_{j=0}^{2q-1}(-g/a)^j$. The ideal contains $z_{-1}^s$
and all higher powers. By minimality, these powers span the ideal.
Every tail is homogeneous for both gradings.
To determine which tails are submodules, we use
\begin{equation}\label{eq:commute}
 v y_{-1}^{q-1}=\sum_{j=0}^{q-1}y_{-1}^{q-1-j}(\operatorname{ad} y_{-1})^j(v).
\end{equation}
Iterating $vy_{-1}=y_{-1}v-[y_{-1},v]$ gives coefficients
$(-1)^j\binom{q-1}{j}$, all equal to one in $\FF$ since
$(1+T)^{q-1}=(1+T^q)/(1+T)$.

For $1\le s<c$, consider the vector $y_{-1}^{q-1}v_\lambda$.
Taking $v=z_{q-2}$ in \eqref{eq:commute} gives the iterated
bracket $z_{q-2-j}$ by \eqref{eq:lower}. For $j\le q-2$ this
bracket annihilates $v_\lambda$, leaving only the term for $j=q-1$,
namely $z_{-1}v_\lambda$. Since $y_{-1}^{q-1}v_\lambda$ equals
$2^{q-1}z_{-1}^{c-1}v_\lambda$, it belongs to the tail.
Stability therefore forces $s=1$, and $z_0z_{-1}v_\lambda=\lambda v_\lambda$
forces $\lambda=0$. At this weight the tail is the kernel of the
map $K_0(0)\to \FF$ sending $v_0$ to $1$. The odd vector $z_{-1}v_0$
has weight $-1/2$ and is annihilated by all positive generators
according to \eqref{eq:lower}.

The last nonzero tail is spanned by $w=y_{-1}^{q-1}z_{-1}v_\lambda$.
This vector has weight $\lambda+1/2$ and is killed by $z_{-1}$.
Applying \eqref{eq:commute} to $z_{-1}v_\lambda$ leaves only the
terms with lowered indices $0,-1$. For $k>0$,
$y_k z_{-1}v_\lambda=-z_{k-1}v_\lambda/2=0$ and
$z_k z_{-1}v_\lambda=y_kv_\lambda=0$. Thus the terms with $j<i$
vanish, and $j>i+1$ lowers the index below the allowed range.
For $j=i,i+1$, writing $a=y_{-1}$ and $x=z_{-1}$, we obtain
\[
\begin{aligned}
 y_iw&=a^{q-1-i}y_0xv_\lambda+a^{q-2-i}axv_\lambda,\\
 z_iw&=a^{q-1-i}z_0xv_\lambda+a^{q-2-i}x^2v_\lambda .
\end{aligned}
\]
All exponents remain nonnegative at $i=q-2$. For $y_i$ the
coefficients $\lambda-1/2$ and $1$ come from $y_0$ and $y_{-1}$.
For $z_i$ the coefficients $\lambda$ and $1/2$ come from
$z_0z_{-1}v_\lambda$ and $z_{-1}^2v_\lambda$. Hence
\begin{equation}\label{eq:last}
\begin{aligned}
 y_i w&=(\lambda+1/2)y_{-1}^{q-1-i}z_{-1}v_\lambda &&(i\ge1),\\
 z_i w&=(\lambda+1/2)y_{-1}^{q-1-i}v_\lambda &&(i\ge0).
\end{aligned}
\end{equation}
The action of $z_0$ excludes all weights except $-1/2$. At $-1/2$
the line is odd and trivial. The first inclusion of $\Pi L_0(0)$
in \eqref{eq:kac} sends the odd generator to $w$.
The unique nonzero proper submodule at $0$ is simple.
The map from $\Pi K_0(-1/2)$ sending its generator to $z_{-1}v_0$
induces the second inclusion. It sends $x^j v_{-1/2}$ to $x^{j+1}v_0$
with parity reversed in the source. Its kernel is the last line,
since the first $c$ images are distinct PBW basis vectors.
Both quotient maps are canonical. Uniqueness of the nonzero proper
submodule in each case precludes a splitting and gives the stated
bases. The images in \eqref{eq:kac} are generated by $x^c v_{-1/2}$
and $xv_0$, respectively. With the highest vectors of both heads
in degree zero, the graded kernels are $(\Pi L_0(0))\langle-c\rangle$
and $(\Pi L_0(-1/2))\langle-1\rangle$, respectively.

The ideal $N_{>0}$ of elements of positive degree in $N$ is
nilpotent because the degrees are bounded. Its common kernel in
any nonzero module is nonzero and stable under $y_0$ by
Lemma~\ref{lem:grading}. Since $T^p-T$ has distinct roots in $\Fp$,
the kernel contains a $y_0$-eigenvector, which we may take to be
homogeneous in the supermodule case. This vector generates the simple module, a quotient of $K_0(\lambda)$ up to parity.

The line $\ker z_{-1}$ in $L_0(\lambda)$ is spanned by
$z_{-1}^{\ell_\lambda-1}v_\lambda$. Its weight is
$\lambda-(\ell_\lambda-1)/2$. Writing $\operatorname{par}$ for parity, we obtain
\begin{equation}\label{eq:bottom}
 \bigl(\operatorname{wt}_{y_0}(\ker z_{-1}),\,\operatorname{par}(\ker z_{-1})\bigr)
 =
 \begin{cases}
  (\lambda+1/2,\,1) & \text{if }\lambda\text{ is typical},\\
  (0,\,0)           & \text{if }\lambda=0,\\
  (1/2,\,0)         & \text{if }\lambda=-1/2.
 \end{cases}
\end{equation}
As the typical weights vary, translation by $1/2$ omits exactly
$1/2$ and $0$. The two atypical cases in \eqref{eq:bottom} supply
these weights since $-(c-1)/2=1-q$ in $\FF$.
The resulting weights exhaust $\Fp$ without repetition.
Parity reversal changes the parity of each line, proving the
classification in both categories.\label{end:pf:strings}
\end{proof}

\begin{thm}\label{thm:characters}
Let $e^\alpha$ denote the basis element of the integral group
ring of the additive group $\Fp$ indexed by $\alpha$.
With the even highest vector in degree zero, the joint character
in $\Z[\Fp][t,t^{-1},u]/(u^2-1)$ is
\begin{equation}\label{eq:joint}
 \operatorname{Ch}L_0(\lambda)
 =\sum_{j=0}^{\ell_\lambda-1} t^{-j}u^j e^{\lambda-j/2}.
\end{equation}
Write $S_{y_0}=\sum_{\alpha\in\Fp} e^\alpha$. The ordinary and signed
weight characters are
\begin{equation}\label{eq:weights}
 \bigl(\ch_{y_0} L_0(\lambda),\,\operatorname{sch}_{y_0} L_0(\lambda)\bigr)
 =
 \begin{cases}
  \bigl((2q/p)S_{y_0},\,0\bigr)       & \text{if }\lambda\text{ is typical},\\
  \bigl((2q/p)S_{y_0}-e^0,\,e^0\bigr) & \text{if }\lambda=-1/2,\\
  (e^0,\,e^0)                         & \text{if }\lambda=0.
 \end{cases}
\end{equation}
The graded dimension is $\sum_{j=0}^{\ell_\lambda-1}t^{-j}$.
For the torus acting on $A$ by degree, choose $r\in\Z$ reducing
to $2\lambda$ in $\FF$. The rational character of the corresponding
lift is $\sum_{j=0}^{\ell_\lambda-1}T^{r-j}$.\label{end:thm:characters}
\end{thm}
\begin{proof}\label{pf:characters}
For $\epsilon=0,1$, the coefficient of $t^d u^\epsilon e^\alpha$
is the dimension of the subspace of degree $d$, parity $\epsilon$
and weight $\alpha$. These dimensions lie in $\Z$. The $p$-character
$\chi$ specifies the central reduction. The vector indexed by $j$
in Proposition~\ref{pro:strings} has degree $-j$, parity $j\bmod2$
and weight $\lambda-j/2$. Forgetting weight and parity gives the
graded dimension.

At $t=1$, the specializations $u=1$ and $u=-1$ give the ordinary
character and the supercharacter, respectively. For a full string,
separating the terms $j=2a$ and $j=2a+1$, $0\le a<q$, before
specializing $u$ gives
\[
 \sum_{a=0}^{q-1}e^{\lambda-a}
 +u\sum_{a=0}^{q-1}e^{\lambda-1/2-a}
 =\frac qp(1+u)S_{y_0}.
\]
In each sum write $a=bp+i$ with $0\le i<p$ and $0\le b<q/p$.
Each weight occurs once for each fixed $b$. The multiplicity
$q/p$ lies in $\Z$ even when its image in $\FF$ vanishes.
At $-1/2$ the omitted vector is odd of weight $-1/2-c/2=0$.
At $0$ only the first vector remains. The ordinary dimensions
are $2q,2q-1,1$ in the order of \eqref{eq:weights}, and the
superdimensions are $0,1,1$. The corresponding pairs of even
and odd dimensions are $(q,q),(q,q-1),(1,0)$.

For $s\in\mathbb G_m$, let $s$ act by $s^d$ in degree $d$
of $A$ and by $s^{r-j}$ on $z_{-1}^j v_\lambda$. An element of
degree $d$ raises the exponent by $d$, so
$s\cdot(vm)=(s\cdot v)(s\cdot m)$. The exponents are integral,
and the differentials are $2\operatorname{ad} y_0$ and $2y_0$,
respectively, since $r-j$ reduces to $2\lambda-j$.
The factor $(-1)^j$ gives the signed torus character.
Changing the lift by $mp$ multiplies both torus characters by $T^{mp}$
and preserves parity. Applying $\Pi$ multiplies \eqref{eq:joint}
by $u$ and negates the signed characters.\label{end:pf:characters}
\end{proof}

\section{Projective indecomposable supermodules}\label{sec:projectives}

\begin{lem}\label{lem:opposite}
For $1\le s\le 2q$, let $W_0^{(s)}(\eta)=A/(A(y_0-\eta)+Az_{-1}^s)$
with even generator $v$. Then
\[
 W_0^{(s)}(\eta)=\bigoplus_{j=0}^{s-1}Nz_{-1}^jv,\qquad
 W_0(\eta)\simeq W_0^{(1)}(\eta),\qquad \dim W_0^{(s)}(\eta)=sD.
\]
The opposite induced modules have simple heads given by
\begin{equation}\label{eq:opposite}
\begin{gathered}
 \hd W_0(\lambda+1/2)\simeq\Pi L_0(\lambda)\quad(\lambda\text{ typical}),\\
 \hd W_0(0)\simeq L_0(0),\qquad \hd W_0(1/2)\simeq L_0(-1/2).
\end{gathered}
\end{equation}
\end{lem}
\begin{proof}\label{pf:opposite}
The defining relations imply that the cyclic $B^-$-module is spanned by
$z_{-1}^jv$ for $0\le j<s$. To prove independence, consider a basis
$v_0,\ldots,v_{s-1}$ of parities $0,1,0,\ldots$ with actions
\[
 z_{-1}v_j=v_{j+1},\quad v_s=0,\quad y_{-1}=2z_{-1}^2,\quad
 y_0v_j=(\eta-j/2)v_j .
\]
For $j<s-1$, the difference between $y_0z_{-1}v_j$ and
$z_{-1}y_0v_j$ is $-v_{j+1}/2$. Both terms vanish for $j=s-1$.
Applying the product rule to the square of $z_{-1}$ gives the
required commutator with $y_{-1}$. The eigenvalues lie in $\Fp$
and $z_{-1}^{2q}=0$, so $y_0^p=y_0$ and $y_{-1}^q=0$.
This verifies all the relations and proves linear independence.
The induced module maps to the quotient by the left ideal via $a\otimes v_j\mapsto az_{-1}^jv$. Its inverse sends $av$ to
$a\otimes v_0$ and is well defined since $y_0-\eta$ and
$z_{-1}^s$ annihilate $v_0$. Both composites fix the respective
generators. The order $NB^-$ of Lemma~\ref{lem:pbw} gives a free
copy of $N$ generated by each $z_{-1}^jv$.

An even map $W_0(\eta)\to S$ is determined by the image of the
generator, an even vector of weight $\eta$ in $\ker z_{-1}$.
Conversely, for such a vector $w$, the assignment
$a\otimes v_\eta\mapsto aw$ is balanced over $B^-$ since
$y_0 w=\eta w$ and $z_{-1}w=0$ also imply $y_{-1}w=0$.
This construction inverts evaluation at $1\otimes v_\eta$.
By \eqref{eq:bottom}, the space of maps is one-dimensional for
exactly one simple target up to isomorphism and zero for all
others. The same holds for ordinary modules upon omitting $\Pi$.
Reversing the parity of the source reverses that of its unique
simple quotient. Every maximal submodule is the kernel of a
simple quotient map. All these kernels coincide, proving
\eqref{eq:opposite}.\label{end:pf:opposite}
\end{proof}

\begin{pro}\label{pro:exceptional}
Put $X=y_{q-2}y_1$ and define the cyclic modules with even generators
\begin{equation}\label{eq:cyclic}
\begin{aligned}
 Q(-1/2)&=A/(A(y_0-1/2)+Az_{-1}^2),\\
 Q(0)&=A/(Ay_0+A(z_{-1}-4Xy_{-1}^{q-1}z_{-1})).
\end{aligned}
\end{equation}
There are exact sequences
\begin{equation}\label{eq:extensions}
\begin{aligned}
 0&\longrightarrow\Pi W_0(0)\longrightarrow Q(-1/2)
                          \longrightarrow W_0(1/2)\longrightarrow0,\\
 0&\longrightarrow\Pi W_0(1/2)\longrightarrow Q(0)
                          \longrightarrow W_0(0)\longrightarrow0 .
\end{aligned}
\end{equation}
Both sequences remain nonsplit upon forgetting parity. The heads of
$Q(-1/2)$ and $Q(0)$ are $L_0(-1/2)$ and $L_0(0)$, respectively.\label{end:pro:exceptional}
\end{pro}
\begin{proof}\label{pf:exceptional}
In $Q(-1/2)=W_0^{(2)}(1/2)$, the vector $z_{-1}v$ is odd, has
weight zero and is annihilated by $z_{-1}$. The first inclusion
sends the odd generator to $z_{-1}v$. Its image $Nz_{-1}v$ has
dimension $D$ by Lemma~\ref{lem:opposite}. The induced map from
$\Pi W_0(0)$ is the bijection $aw\mapsto az_{-1}v$ between these
two free copies of $N$, where $w$ denotes the generator of the source.
In the decomposition $Nv\oplus Nz_{-1}v$, the projection onto
$W_0(1/2)$ identifies the first copy of $N$ with the target
and annihilates the second. This proves exactness.

For the second sequence, let $W_0^{(2q)}(0)=A/Ay_0$ with generator $v$.
The natural projection onto $W_0(0)$ has kernel
\begin{equation}\label{eq:J}
 J=Az_{-1}v=\bigoplus_{j=1}^{c}Nz_{-1}^jv\simeq\Pi W_0^{(c)}(-1/2).
\end{equation}
The vector $z_{-1}v$ has weight $-1/2$, is odd and is annihilated by $z_{-1}^c$.
The epimorphism onto $J$ is an isomorphism by the common dimension $cD$. With $v$ in degree zero, the
graded isomorphism in \eqref{eq:J} shifts the module on the right
by $\langle-1\rangle$. This accounts for all relations on $z_{-1}v$.

Temporarily place the odd generator $w$ of $\Pi W_0(1/2)$ in degree
zero. The module is then concentrated in nonnegative degrees.
The vector $Xw$ has degree $c-1$ and weight $1/2+q-1=-1/2$ in $\FF$.
Since $z_{-1}^cXw$ has degree $-1$, we have $z_{-1}^cXw=0$.
By \eqref{eq:J}, this gives an even map
$\phi:J\to\Pi W_0(1/2)$ defined by $z_{-1}v\mapsto Xw$.
We use this grading only to verify the relation.

The factor $y_1$ acts first in $X$. The bracket $[y_{q-2},y_1]$
vanishes by the upper bound on the indices. Keeping $y_{-1}^{q-1}$
to the left of $X$ and using $y_{-1}w=0$, we obtain
\begin{equation}\label{eq:quarter}
\begin{aligned}
 y_{-1}^{q-1}Xw
 &=\big((\operatorname{ad} y_{-1})^{q-1}(y_{q-2}y_1)\big)w\\
 &=\left(y_{-1}y_1+(q-1)y_0^2+\binom{q-1}{2}y_1y_{-1}\right)w\\
 &=(y_0-y_0^2)w=\tfrac14 w .
\end{aligned}
\end{equation}
For the first two equalities, put $a=y_{-1}$ and
$\partial_a=\operatorname{ad}a$. For any $U$, we have
$aUw=[a,U]w$ since $aw=0$. Successively replacing $U$ by
$\partial_a^j U$ gives $a^mUw=(\partial_a^m U)w$.
Iterating the product rule by Pascal's identity yields
\[
 \partial_a^m X=\sum_{j=0}^m\binom mj
   (\partial_a^{m-j} y_{q-2})(\partial_a^j y_1).
\]
Only the first three terms contribute, since $\operatorname{ad} y_{-1}$
can act at most twice on $y_1$ before the result vanishes.
When $m=q-1$ the first factors are $y_{-1},y_0,y_1$, respectively.
The last equality uses $[y_{-1},y_1]=y_0$, $q=0$ in $\FF$ and $y_0w=w/2$.
By \eqref{eq:quarter}, $\phi$ is surjective and
$r=(z_{-1}-4Xy_{-1}^{q-1}z_{-1})v$ lies in $\ker\phi$.
Indeed, $4y_{-1}^{q-1}\phi(z_{-1}v)=w$ and
$\phi(r)=Xw-4X(w/4)=0$. Since $Ar\subseteq J$, passing from
$A/Ay_0$ to the quotient by $Ar$ replaces the kernel $J$ by
$J/Ar$ and leaves the target unchanged.

Let $\tilde v$ be the generator of $W_0^{(2q)}(0)/Ar=Q(0)$. In $J/Ar$ we have
\begin{equation}\label{eq:inverse}
 w'=4y_{-1}^{q-1}z_{-1}\tilde v,\qquad z_{-1}w'=2y_{-1}^q\tilde v=0,\qquad z_{-1}\tilde v=Xw'.
\end{equation}
The odd vector $w'$ has weight $-(q-1)-1/2=1/2$ in $\FF$.
Sending $w$ to $w'$ defines a map $\psi:\Pi W_0(1/2)\to J/Ar$.
The induced map $\bar\phi$ sends $w'$ to $w$ by \eqref{eq:quarter}.
The other composite $\psi\bar\phi$ fixes $z_{-1}\tilde v$ by
\eqref{eq:inverse}. These vectors generate, so the maps are inverse
and $\ker\phi=Ar$. Composing $\psi$
with the inclusion of $J/Ar$ gives the second inclusion in
\eqref{eq:extensions}. The projection sends $\tilde v$ to the
generator of $W_0(0)$.

Consider an ordinary simple quotient of $Q(-1/2)$. If $z_{-1}v$
has nonzero image, the submodule it generates maps onto the quotient.
By \eqref{eq:opposite}, the quotient must then be $L_0(0)$, on
which $z_{-1}$ acts as zero, a contradiction. For $Q(0)$, a nonzero
image of $w'$ would force the quotient to be $L_0(-1/2)$. This
is impossible since $w'=4\cdot 2^{q-1}z_{-1}^c\tilde v$ and $z_{-1}^c L_0(-1/2)=0$.
Every map to a simple module therefore annihilates the generator
of the kernel, namely $z_{-1}v$ in the first case and $w'$ in the
second. Each simple quotient map factors uniquely through the
corresponding right-hand term of \eqref{eq:extensions}.
By Proposition~\ref{pro:strings}, the same holds for even maps.
Lemma~\ref{lem:opposite} gives the heads in both categories.
A direct sum of two nonzero finite-dimensional modules has at
least two distinct maximal submodules, one from a simple quotient
of each summand. The simple heads thus preclude both splittings.\label{end:pf:exceptional}
\end{proof}

\begin{remark}\label{rem:order}
In the presentation of $Q(0)$, the order of the factors and the
scalar can be determined separately. In a quotient with $y_0\tilde v=0$,
put $s=z_{-1}\tilde v$. If $s=4y_{-1}^{q-1}Xs$, then $y_{-1}s=0$ and $y_0s=-s/2$.
Repeating the calculation in \eqref{eq:quarter} at this weight gives
$s=4(y_0-y_0^2)s=-3s$, so $s=0$.
For the original order, suppose $s=\gamma Xy_{-1}^{q-1}s$.
The vector $y_{-1}^{q-1}s$ has weight $1/2$ and is annihilated by $y_{-1}$.
Applying $y_{-1}^{q-1}$ gives $y_{-1}^{q-1}s=(\gamma/4)y_{-1}^{q-1}s$.
For $\gamma\ne4$, we again obtain $s=0$. Either modification
therefore presents the cyclic module $W_0(0)$, since both modified
relations hold in that module.\label{end:rem:order}
\end{remark}

\begin{lem}\label{lem:regular}
Let $B$ be a finite-dimensional unital algebra over an algebraically
closed field, and let $S_i$ represent the isomorphism classes of
simple left modules. For each $i$, there is a unique finitely
generated indecomposable projective $T_i$ up to isomorphism with
$\dim\Hom_B(T_i,S_j)=\delta_{ij}$.
These modules exhaust the finitely generated indecomposable
projectives, cover the corresponding simples and satisfy
$B\simeq\bigoplus_i T_i^{\oplus\dim S_i}$ as left modules.\label{end:lem:regular}
\end{lem}
\begin{proof}\label{pf:regular}
This is the decomposition of the regular module in
\cite[Theorem 7.6, p.~107 of the arXiv version]{EG}. We recall the proof.
Decompose the regular module into indecomposable summands by
induction on dimension. Free modules lift maps along surjections
on a basis, and direct summands inherit projectivity.

Let $T$ be a finite-dimensional indecomposable projective.
For $f\in\operatorname{End}_B(T)$ and sufficiently large $d$,
$T=\ker f^d\oplus\operatorname{im} f^d$.
Finite dimensionality gives $d$ with $\ker f^d=\ker f^{2d}$.
If $f^d v\in\ker f^d$, then $f^{2d}v=0$, so $v\in\ker f^d$
and $f^d v=0$. The rank-nullity theorem gives the decomposition.
Both summands are submodules, so $f$ is either invertible or nilpotent.
Choose a simple quotient $\pi:T\to S$. If a submodule $U$ maps onto
$S$, lift $\pi$ through $U\to S$ and compose with the inclusion.
The resulting endomorphism $f$ satisfies $\pi f=\pi$, so it cannot be
nilpotent. Hence $f$ is invertible and $U=T$. Every proper submodule
lies in $\ker\pi$, proving that the quotient map is a cover with a
unique maximal submodule. Endomorphisms of $S$ are scalar, since each has
a nonzero eigenspace over the ground field, necessarily a submodule. A nonzero map to a simple module is surjective with
maximal kernel, necessarily $\ker\pi$. Factoring through $T/\ker\pi$
gives $\Hom_B(T,S_j)\simeq\Hom_B(S,S_j)$, of dimension one for $S_j\simeq S$
and zero otherwise.

Every simple module is cyclic and hence a quotient of some summand
of $B$. For two indecomposable projectives covering the same simple
module, lift one quotient map through the other. The lift is
surjective by superfluity of the kernel and splits by projectivity
of the target. Indecomposability of the source makes it an isomorphism.
Evaluation at $1$ identifies $\Hom_B(B,S_i)$ with $S_i$, so the
multiplicity of the corresponding cover is $\dim S_i$.
If $B=\bigoplus_j T_j^{\oplus b_j}$, the preceding Hom calculation
gives $\sum_j b_j\delta_{ji}=b_i$ for the dimension of this space.
Every finite indecomposable projective has a simple quotient,
so the list is complete.\label{end:pf:regular}
\end{proof}

\begin{thm}\label{thm:covers}
For typical $\lambda$, put $Q(\lambda)=\Pi W_0(\lambda+1/2)$.
These modules and those in \eqref{eq:cyclic} give the projective covers
\begin{equation}\label{eq:covers}
 \begin{aligned}
 P_0(\lambda)&\simeq\Pi W_0(\lambda+1/2) &&(\lambda\text{ typical}),\\
 P_0(-1/2)&\simeq A/(A(y_0-1/2)+Az_{-1}^2),\\
 P_0(0)&\simeq A/(Ay_0+A(z_{-1}-4Xy_{-1}^{q-1}z_{-1})).
 \end{aligned}
\end{equation}
The covers have dimensions $Dm_\lambda$. Their underlying modules
exhaust the ordinary indecomposable projectives. In the category
with even maps, the $P_0(\lambda)$ and $\Pi P_0(\lambda)$ give all
indecomposable projectives without repetition.\label{end:thm:covers}
\end{thm}
\begin{proof}\label{pf:covers}
Apply Lemma~\ref{lem:regular} to the underlying algebra of $A$,
which is finite-dimensional by Lemma~\ref{lem:pbw}.
Proposition~\ref{pro:strings} lists its ordinary simple modules.
For each $\lambda$, lift the ordinary cover map
$\widetilde P_0(\lambda)\to L_0(\lambda)$ through $Q(\lambda)\to L_0(\lambda)$.
The image of the lift maps onto the simple head of $Q(\lambda)$
by Lemma~\ref{lem:opposite} and Proposition~\ref{pro:exceptional}.
Writing $g_\lambda$ for the lift and $\pi$ and $\pi_Q$ for the quotient
maps, we have $\pi_Qg_\lambda=\pi$. A proper image would lie in the
unique maximal submodule, giving $\pi=0$. This proves surjectivity
without assuming projectivity in \eqref{eq:cyclic}.

Each $Q(\lambda)$ has dimension $Dm_\lambda$ by \eqref{eq:extensions}
and Lemma~\ref{lem:opposite}. The regular decomposition gives
\begin{equation}\label{eq:sum}
\begin{aligned}
 \sum_\lambda\ell_\lambda\dim\widetilde P_0(\lambda)&=\dim A,\\
 \sum_\lambda\ell_\lambda\dim Q(\lambda)
 &=D\big((p-2)2q+2+2(2q-1)\big)=2pqD .
\end{aligned}
\end{equation}
The second sum has $p-2$ typical terms. The atypical weights
contribute $2D$ and $2(2q-1)D$. Subtracting in \eqref{eq:sum} yields
$\sum_\lambda \ell_\lambda\dim\ker g_\lambda=0$ in $\Z$.
Every $\ell_\lambda$ is positive, so each lift is an isomorphism.

For a lifting problem with even maps and source $Q(\lambda)$, take
an ordinary lift $f:Q(\lambda)\to U$. On a supermodule $V$ write
$\sigma_V v=(-1)^{\bar v}v$ for homogeneous $v$. The average
$(f+\sigma_U f\sigma_{Q(\lambda)})/2$ is even and $A$-linear.
The two signs from commuting a homogeneous algebra element with
the parity operators cancel. For homogeneous $a$,
$\sigma_U f\sigma_Q(av)=(-1)^{\bar a}\sigma_U(af\sigma_Qv)
=a\sigma_U f\sigma_Qv$. Conjugation by the two parity operators
fixes the average. If $\beta:U\to V$ is the even surjection and
$\beta f=\alpha$ is even, then
$\beta\sigma_U f\sigma_Q=\sigma_V\alpha\sigma_Q=\alpha$.
Since two is invertible, the average is an even lift.
Superfluity of the kernel for ordinary submodules implies
superfluity for graded submodules. This proves the cover property
with even maps, also after applying $\Pi$. Every indecomposable
projective has a simple quotient. Lifting the quotient map to the
cover of this simple module gives a split surjection as in
Lemma~\ref{lem:regular}, hence an isomorphism.
The heads distinguish the covers.\label{end:pf:covers}
\end{proof}

For ordinary modules we use the triangular decomposition of
Holmes and Nakano \cite[Assumption (2.1), Corollary 4.3 and
Theorems 4.4--4.5]{HN}, with the grading reversed for opposite
induction. The middle algebra is $H$ in this case.
Adjoining the parity operator $\sigma$ as in
Notation~\ref{not:modules} replaces it by $H\otimes_{\FF}\FF[C_2]$,
where $C_2=\langle\sigma\rangle$ lies in degree zero.
Both middle algebras are split semisimple. Moving $\sigma$ past a
homogeneous element introduces only a sign, so the decomposition
of Lemma~\ref{lem:pbw} still holds with this middle factor.
In the category with even maps, the parity of the coinducing
functional determines a shift. For the Witt case see
\cite[Proposition 3.7]{SZ}. We compute the shift directly.

\begin{pro}\label{pro:reciprocity}
The opposite filtrations of \eqref{eq:extensions} and
\eqref{eq:covers} satisfy, for $\epsilon=0,1$,
\begin{equation}\label{eq:reciprocity}
\begin{aligned}
 {}[P_0(\lambda):\Pi^\epsilon W_0(\eta)]_{\ev}
  &=[\Pi^{\epsilon+1}K_0(\eta-1/2):L_0(\lambda)]_{\ev},\\
 [P_0(\lambda):W_0(\eta)]_{\tot}
  &=[K_0(\eta-1/2):L_0(\lambda)]_{\tot}.
\end{aligned}
\end{equation}
The multiplicities on the left are independent of the choice of opposite filtration.\label{end:pro:reciprocity}
\end{pro}
\begin{proof}\label{pf:reciprocity}
Matching generators in the PBW basis identifies the restriction of
$W_0(\rho)$ to $B^+$ with $B^+\otimes_H \FF v_\rho$.
This restriction is projective. Evaluation on the inducing line
identifies maps from the induced module with $H$-linear maps
from $\FF v_\rho$, which lift since $H$ is split semisimple.
The inverse extends an $H$-linear map by left multiplication.
The argument respects parity changes.
At each step $0\to U\to V\to\Pi^\delta W_0(\rho)\to0$,
projectivity over $B^+$ lifts the identity of the quotient to a
section. The filtration splits over $B^+$. The same adjunction gives
\[
 \dim\Hom^{\ev}_{B^+}(\Pi^\delta W_0(\rho),\Pi^\epsilon L^0_0(\eta))
 =\delta_{\rho,\eta}\delta_{\delta,\epsilon}.
\]
The first multiplicity in \eqref{eq:reciprocity} equals
$\dim\Hom^{\ev}_{B^+}(P_0(\lambda),\Pi^\epsilon L^0_0(\eta))$.

For a $B^+$-supermodule $V$, define $\operatorname{Coind}(V)=\Hom_{B^+}(A,V)$
using all ordinary left $B^+$-linear maps. Both parity components
of each map remain $B^+$-linear by the calculation with parity
operators in Theorem~\ref{thm:covers}.
Right multiplication defines the left action $(u f)(v)=f(vu)$.
Associativity gives the module law, and a homogeneous $u$
changes the parity of $f$ by $\bar u$. Evaluation at $1$ induces
\begin{equation}\label{eq:adjoint}
 \Hom_A^{\ev}(U,\operatorname{Coind}(V))\simeq\Hom_{B^+}^{\ev}(U,V).
\end{equation}
The inverse sends $g$ to the map $m\mapsto[v\mapsto g(vm)]$.
The resulting functional is left $B^+$-linear and has parity $\bar m$
for homogeneous $m$. Right translation gives $A$-linearity in $m$,
and $(v f)(1)=f(v)$ verifies the inverse formula.

Use the left $B^+$-basis $1,z_{-1},\ldots,z_{-1}^c$ of $A$.
Let $f_j\in \operatorname{Coind}(L^0_0(\eta))$ be determined by
$f_j(z_{-1}^i)=\delta_{ij}v_\eta$. Since $z_{-1}^iy_0=(y_0+i/2)z_{-1}^i$,
\begin{equation}\label{eq:functionals}
 z_{-1}f_j=f_{j-1},\qquad f_{-1}=0,\qquad
 y_0f_j=(\eta+j/2)f_j .
\end{equation}
Writing $x=z_{-1}$, we obtain by evaluation
\[
 (x f_j)(x^i)=f_j(x^{i+1})=\delta_{i+1,j}v_\eta,\qquad
 (y_0f_j)(x^i)=(\eta+i/2)\delta_{ij}v_\eta .
\]
For $i=c$, the first value is zero since $x^{c+1}=0$.
Right translation introduces no sign under our convention that
$\Pi$ preserves the action.
With $L^0_0(\eta)$ in degree zero, $f_j$ vanishes outside degree $-j$
since the positive-degree elements of $B^+$ annihilate this line.
It has degree $j$ and parity $j\bmod2$. Translation by an element
of degree $d$ raises the degree of a functional by $d$.
The positive generators annihilate $f_c$, which is odd of weight
$\eta+c/2=\eta-1/2$. It generates every $f_j$ under
$z_{-1}$. The resulting epimorphism
$\Pi K_0(\eta-1/2)\to \operatorname{Coind}(L^0_0(\eta))$ is an isomorphism since
both modules have dimension $2q$. With the integer grading retained,
the source is $(\Pi K_0(\eta-1/2))\langle c\rangle$ since $f_c$
has degree $c$. Reversing the parity of the target line reverses
that of every functional.

The functor $\Hom_A^{\ev}(P_0(\lambda),-)$ is exact by projectivity.
Since the head is simple with scalar endomorphisms, the functor
has dimension one on $L_0(\lambda)$ and zero on all other simples.
For successive terms $V_{i-1}\subset V_i$ of a composition series,
the difference of the Hom dimensions is the Hom dimension for
$V_i/V_{i-1}$. Summing gives $[V:L_0(\lambda)]_{\ev}$.
Here $V=\operatorname{Coind}(\Pi^\epsilon L^0_0(\eta))$ is
isomorphic to $\Pi^{\epsilon+1}K_0(\eta-1/2)$ since $c$ is odd.
Equation \eqref{eq:adjoint} gives the first equality in
\eqref{eq:reciprocity}. Summing over both values of $\epsilon$
gives the second.\label{end:pf:reciprocity}
\end{proof}

\begin{remark}\label{rem:restriction}
Restriction gives the dimensions without the cyclic presentations. An ordinary cover $\widetilde P_0(\lambda)$ is a
direct summand of a free module and remains projective over $B^+$
by Lemma~\ref{lem:pbw}. The simple $B^+$-modules are precisely
the lines $L^0_0(\eta)$ by nilpotence of $N_{>0}$ and diagonalizability
of $y_0$. Their covers are $B^+\otimes_H \FF v_\eta$ by the projectivity
and Hom calculations above. Each has dimension $D$.
By Lemma~\ref{lem:regular}, the multiplicity of each summand is
the dimension of the ordinary Hom space into $L^0_0(\eta)$.
By \eqref{eq:adjoint} and \eqref{eq:functionals}, ordinary adjunction
gives $[K_0(\eta-1/2):L_0(\lambda)]_{\tot}$ for this dimension.
Summing over $\eta$ gives $m_\lambda$ by \eqref{eq:kac}, recovering
the dimension $Dm_\lambda$. At an atypical weight, the maps in
Proposition~\ref{pro:exceptional} specify the extension of the two
summands over $A$.\label{end:rem:restriction}
\end{remark}

\section{Kac filtrations and Cartan invariants}\label{sec:cartan}

Set $x=z_{-1}$. Normalize $P=P_0(\lambda)$ so that
the highest vector of its head has degree zero. For $r\in\Z$ write
\[
\begin{aligned}
 P^{\ge r}&=A\Bigl(\bigoplus_{j\ge r}P_j\Bigr),&
 a_r(P)&=\dim_{\FF}(P/xP)_r,\\
 \mathcal K_\lambda(r)&=
  \bigl(\Pi^{r\bmod 2}K_0(\lambda+r/2)\bigr)\langle r\rangle .
\end{aligned}
\]
The quotient $P/xP$ is a graded vector space with $H$-action.
The space $xP$ need not be an $A$-submodule.

\begin{pro}\label{pro:flags}
For every $r$ there is a graded isomorphism
\begin{equation}\label{eq:degreepiece}
 P^{\ge r}/P^{\ge r+1}\simeq
       \mathcal K_\lambda(r)^{\oplus a_r(P)}.
\end{equation}

Each $P_0(\lambda)$ admits a filtration by graded $A$-submodules
whose successive quotients are degree shifts of Kac modules or
their parity changes. With this normalization, a factor
with highest vector of degree $r$ is isomorphic to
$\Pi^{r\bmod 2}K_0(\lambda+r/2)$ upon forgetting the integer
grading. The multiplicities by parity and weight are independent of
the Kac filtration, even without the integer grading.\label{end:pro:flags}
\end{pro}
\begin{proof}\label{pf:flags}
The proof of \cite[Theorem 4.4]{HN} and the theory of graded
standard filtrations \cite[Lemmas 4.18--4.19]{BT} both use the
ordering by highest degree. For the semisimple middle algebra
$H\otimes_{\FF}\FF[C_2]$, \cite[Corollary 4.16(a)]{BT} implies
that first extensions between standard modules of the same
highest degree vanish, since their labels admit no strict
inequality. We use the single generator of $U_-$ to identify
the entire subquotient at each degree.

Assign the generators in \eqref{eq:covers} the degrees
\begin{equation}\label{eq:degrees}
 d_\lambda=
 \begin{cases}
 -c &\lambda\text{ typical},\\
 1-c &\lambda=-1/2,\\
 0 &\lambda=0 .
 \end{cases}
\end{equation}
These are the degrees of the corresponding last vectors in
\eqref{eq:bottom}. All relations are homogeneous since
$\deg X=c-1$ and $\deg(y_{-1}^{q-1}z_{-1})=-c$.
Each generator has parity $d_\lambda\bmod2$ and weight
$\lambda+d_\lambda/2$. Lemma~\ref{lem:grading} gives parity
$r\bmod2$ and weight $\lambda+r/2$ in degree $r$ for the cover
and all its graded subquotients. The generators of
the two lower submodules in \eqref{eq:extensions} both have degree $-c$.

By Theorem~\ref{thm:covers}, $P_0(\lambda)$ is projective over $U_-$
since $A$ is free on the left.
For any finite projective $U_-$-module $V$, lifts of a basis of
$V/z_{-1}V$ define a map $U_-^{d}\to V$ with $d=\dim_{\FF} (V/z_{-1}V)$.
Its cokernel $C'$ satisfies $C'=z_{-1}C'$ and vanishes since
$z_{-1}^{2q}=0$. The surjection splits. Reduction modulo
$z_{-1}$ shows that the kernel also equals its product with $z_{-1}$
and vanishes. The lifts form a $U_-$-basis.

Lift a homogeneous basis of $P/xP$ to homogeneous vectors $v_i$
of degrees $r_i$. Freeness and the basis $1,x,\ldots,x^c$ give
\[
 P_j=\bigoplus_{i:\,0\le r_i-j\le c}\FF x^{r_i-j}v_i .
\]
The sum of $P_j$ for $j\ge r$ is $B^+$-stable. Since $A=U_-B^+$, as
$U_-$-modules we have
\[
 P^{\ge r}=U_-\Bigl(\bigoplus_{j\ge r}P_j\Bigr)
           =\bigoplus_{i:\,r_i\ge r}U_-v_i .
\]
Each basis vector of $P_j$ with $j\ge r$ belongs to a summand
with $r_i\ge j\ge r$. Conversely, each $v_i$ with $r_i\ge r$
lies in the generating space. The resulting direct sum is
independent of the lifts.

Modulo $P^{\ge r+1}$ the strings with $r_i>r$ vanish, and those
with $r_i=r$ remain free and independent. Each positive generator
sends such a $v_i$ to a degree greater than $r$ and hence
annihilates its image $\bar v_i$. Since $H$ acts on $\bar v_i$
by its weight, the triangular decomposition gives
$A\bar v_i=U_-\bar v_i$. The homomorphism from $\mathcal K_\lambda(r)$
that sends its generator to $\bar v_i$ maps the basis given by
the $2q$ powers of $x$ bijectively onto the string. The quotient
is therefore a direct sum of $A$-modules, one for each basis
class of degree $r$. Their number is $a_r(P)$. The filtration
is zero above the largest degree and equals $P$ at the smallest. The inverse images of
successive partial sums in each quotient refine the filtration
to one with individual Kac factors.

Each step of any Kac filtration splits upon restriction to $B^-$.
By PBW, $K_0(\nu)$ restricts to $B^-\otimes_H \FF v_\nu$.
Induction from $H$ makes this module and its parity change projective.
Reduction modulo $z_{-1}$ leaves one line of the prescribed weight
and parity in each summand. Since $y_0$ preserves $z_{-1}P_0(\lambda)$,
the multiplicities are determined by the $H$-supermodule
$P_0(\lambda)/z_{-1}P_0(\lambda)$.\label{end:pf:flags}
\end{proof}

\begin{thm}\label{thm:count}
For any $\lambda,\nu\in\Fp$ and $\epsilon=0,1$,
\begin{equation}\label{eq:kaccount}
 [P_0(\lambda):\Pi^\epsilon K_0(\nu)]_{\ev}=\tfrac12 M m_\lambda,
 \qquad [P_0(\lambda):K_0(\nu)]_{\tot}=M m_\lambda .
\end{equation}
\end{thm}
\begin{proof}\label{pf:count}
Write $\ch_t V=\sum_r(\dim_{\FF} V_r)t^r$. Let $F_\lambda(t)$
record the highest degrees of the factors in the graded filtration
of Proposition~\ref{pro:flags}, counted with multiplicity. Set
\begin{equation}\label{eq:products}
\begin{aligned}
 S(t)&=\sum_{j=0}^c t^j,\qquad
 T(t)=\prod_{i=2}^{q-2}\left(\sum_{j=0}^{q-1}t^{2ij}\right)
            \prod_{i=1}^{q-2}(1+t^{2i+1}),\\
 s_\lambda(t)&=
 \begin{cases}
 1 &\lambda\text{ typical},\\
 1+t &\lambda=-1/2,\\
 1+t^c &\lambda=0.
 \end{cases}
\end{aligned}
\end{equation}
In the PBW product for $N$, the factors for $y_1,z_0$ give
$(1+t)\sum_{j=0}^{q-1}t^{2j}=S(t)$, so $\ch_t N=S(t)T(t)$.
An opposite factor generated in degree $d$ contributes
$t^d S(t)T(t)$. By \eqref{eq:extensions} and \eqref{eq:degrees},
the generator degrees are $(-c)$ at typical weights, $(-c,1-c)$ at $-1/2$
and $(-c,0)$ at $0$. A Kac factor of highest degree $r$ contributes
$t^{r-c}S(t)$. Additivity of graded characters gives
\begin{equation}\label{eq:divide}
 t^{-c}S(t)F_\lambda(t)=\ch_t P_0(\lambda)
       =t^{-c}S(t)T(t)s_\lambda(t).
\end{equation}
The $U_-$-basis of Proposition~\ref{pro:flags} also gives
$F_\lambda(t)=\sum_r a_r(P_0(\lambda))t^r$. Each basis class of
degree $r$ contributes $\sum_{i=0}^c t^{r-i}=t^{r-c}S(t)$
to the middle term. Since $\Z[t,t^{-1}]$ is an integral domain
and $S(t)\ne0$, cancellation gives $F_\lambda=T s_\lambda$.
In particular, the highest degrees are nonnegative and their
multiplicities are the same in every graded Kac filtration.
Cancellation must precede reduction since $(1-t)S(t)=1-t^{2q}$
vanishes modulo $t^{2p}-1$.

Since $q\ge5$, the factors of $T(t)$ from $y_2,z_1$ give
\[
 (1+t^3)\sum_{j=0}^{q-1}t^{4j}.
\]
The residues $4j$ modulo $2p$ represent each even class
$q/p$ times, since $4$ has additive order $p$. Adding three
gives each odd class with the same multiplicity. Multiplication
by a monomial translates the residue classes, so all $2p$ classes
occur equally often in $F_\lambda$.
We have $T(1)=D/(2q)=pM$ and $s_\lambda(1)=m_\lambda$.
To compute the multiplicity of a residue $b$, write $j=ap+i$,
$0\le i<p$. For even $b$ the congruence is $2i=b/2\pmod p$,
and for odd $b$ it is $2i=(b-3)/2\pmod p$. In either case
$i$ is unique for each $a$. Let $R(t)$ denote the product of
the remaining factors of $F_\lambda$. Summing over the translates gives
\[
 \sum_{r\equiv b\ (2p)}[t^r]F_\lambda(t)
 =\frac qp R(1)=\frac{F_\lambda(1)}{2p}
 =\frac{pM m_\lambda}{2p}.
\]
The common multiplicity is $Mm_\lambda/2$, an integer by $M=2^{q-2}q^{q-3}/p$.
The pair $(\lambda+r/2,r\bmod2)$ determines $r$ modulo $2p$
and ranges over all pairs of weights and parities since $p$ is odd.
A prescribed label imposes the congruences
$r\equiv 2(\nu-\lambda)\pmod p$ and $r\equiv\epsilon\pmod 2$.
The two lifts modulo $2p$ differ by $p$, so exactly one has the
required parity. Summing over both parities proves
\eqref{eq:kaccount}.\label{end:pf:count}
\end{proof}

\begin{thm}\label{thm:cartan}
Order the weights as $0,1,\ldots,p-1$ and write
$m=(m_\lambda)_\lambda$ as a column vector. Rows index projective covers and
columns index simple modules. With parity retained, the unshifted
labels precede the shifted labels in the same order on both axes.
The total and parity-sensitive Cartan matrices are, respectively,
\begin{equation}\label{eq:cartan}
 C=Mmm^{\mathsf T},\qquad
 C_{\ev}=\frac12\begin{pmatrix}C&C\\ C&C\end{pmatrix}.
\end{equation}
Both have rank one over $\mathbb Q$. The ordinary module category
and the supermodule category with even morphisms each have one block.\label{end:thm:cartan}
\end{thm}
\begin{proof}\label{pf:cartan}
Among the $K_0(\nu)$, each label $\mu$ occurs once as a head.
For atypical $\mu$ it occurs once more in the other atypical
module by \eqref{eq:kac}. Hence
$\sum_\nu[K_0(\nu):L_0(\mu)]_{\tot}=m_\mu$.
For each occurrence, one choice of parity for the Kac module
gives $L_0(\mu)$ and the other gives $\Pi L_0(\mu)$. Write
$d_{\nu,\mu}^{i}=[K_0(\nu):\Pi^i L_0(\mu)]_{\ev}$ with $i$ taken
modulo two. Refining each Kac factor by a composition series
gives, for $\delta=0,1$,
\[
\begin{aligned}
 {}[P_0(\lambda):\Pi^\delta L_0(\mu)]_{\ev}
 &=\sum_{\nu,\epsilon}
 [P_0(\lambda):\Pi^\epsilon K_0(\nu)]_{\ev}
 d_{\nu,\mu}^{\delta-\epsilon}\\
 &=\tfrac12 Mm_\lambda\sum_{\nu}(d_{\nu,\mu}^{0}+d_{\nu,\mu}^{1}).
\end{aligned}
\]
The multiplicity in \eqref{eq:kaccount} is independent of $\nu,\epsilon$.
The remaining sum equals $m_\mu$, so
\begin{equation}\label{eq:entries}
 [P_0(\lambda):L_0(\mu)]_{\ev}=[P_0(\lambda):\Pi L_0(\mu)]_{\ev}
 =\tfrac12 M m_\lambda m_\mu.
\end{equation}
Reversing the parity of the cover interchanges the two groups of
columns. Forgetting parity gives the sum in \eqref{eq:parity},
since the factors remain simple by Proposition~\ref{pro:strings}.
This proves \eqref{eq:cartan}. The two matrices are nonzero scalar
multiples of the outer products of $m$ and
$(m^{\mathsf T},m^{\mathsf T})^{\mathsf T}$ with themselves, respectively.

The algebra $A^\#$ of Notation~\ref{not:modules}
models the category with even morphisms.
For a central idempotent $e$ in either algebra,
$V=eV\oplus(1-e)V$ since $e(1-e)=0$ and $e+(1-e)=1$.
This also holds for subquotients. If $e$
acts as the identity on an indecomposable module, it acts as the
identity on every composition factor. An indecomposable cover
and its head belong to the same block. Its row has only positive entries,
so the block contains all simple modules.
Any other nonzero block would have a simple quotient of its
regular module, a contradiction.\label{end:pf:cartan}
\end{proof}

\begin{cor}\label{cor:dimensions}
For $\ell=(\ell_\lambda)_\lambda$, put
$\ell_*=(\ell^{\mathsf T},\ell^{\mathsf T})^{\mathsf T}$ and $m_*=(m^{\mathsf T},m^{\mathsf T})^{\mathsf T}$. Then
\begin{equation}\label{eq:dimensions}
\begin{aligned}
 m^{\mathsf T}\ell&=2pq,&
 C\ell&=Dm,& \ell^{\mathsf T}C\ell&=2pqD,\\
 &&C_{\ev}\ell_*&=Dm_*,&
 \ell_*^{\mathsf T}C_{\ev}\ell_*&=4pqD .
\end{aligned}
\end{equation}
\end{cor}
\begin{proof}\label{pf:dimensions}
The scalar product is $(p-2)2q+2+2(2q-1)$.
The two atypical terms sum to $4q$, so $m^{\mathsf T}\ell=2pq$.
The identity $2pqM=D$ gives
\[
\begin{aligned}
 C\ell&=Mm(m^{\mathsf T}\ell)=Dm,&
 \ell^{\mathsf T}C\ell&=D(\ell^{\mathsf T}m)=2pqD,\\
 C_{\ev}\ell_*&=\tfrac M2m_*(2m^{\mathsf T}\ell)=Dm_*,&
 \ell_*^{\mathsf T}C_{\ev}\ell_*&=2D(\ell^{\mathsf T}m)=4pqD.
\end{aligned}
\]
The quadratic forms give the dimensions of $A$ and $A^\#$.
For the regular supermodule $A$, the spaces of even homomorphisms
to $L_0(\lambda)$ and $\Pi L_0(\lambda)$ have dimensions
$\dim (L_0(\lambda))_{\bar0}$ and $\dim (L_0(\lambda))_{\bar1}$,
respectively, by evaluation at $1$. Taking the even component
is exact, so $A$ is projective in this category.
The simple heads of its indecomposable summands give combined
multiplicity $\ell_\lambda$ at each label. This accounts for
the single occurrence of $\dim A$ in \eqref{eq:sum}.\label{end:pf:dimensions}
\end{proof}

\begin{example}\label{ex:five}
For $p=5$ and $n=1$, $q=5$, $-1/2=2$, $c=9$ and
\[
 m=(2,1,2,1,1)^{\mathsf T},\quad
 \ell=(1,10,9,10,10)^{\mathsf T},\quad D=2000,\quad M=40.
\]
Here $2^{-1}=3$ in $\mathbb F_5$, $D=2^4\cdot5^3$ and
$M=2000/(2\cdot5\cdot5)$. The five strings end at weights $0,4,3,1,2$.
In the same order the ordinary characters are
$e^0,2S_{y_0},2S_{y_0}-e^0,2S_{y_0},2S_{y_0}$.
Only the labels $0,2$ have nonzero supercharacters, both equal to $e^0$.
One choice of top torus exponents is $0,2,4,6,8$.

The covers at weights $1,3,4$ are $\Pi W_0(4),\Pi W_0(1),\Pi W_0(2)$,
respectively. The cover at weight $0$ has a submodule $\Pi W_0(3)$
with quotient $W_0(0)$, and the cover at weight $2$ has a submodule
$\Pi W_0(0)$ with quotient $W_0(3)$.
For each Kac weight, \eqref{eq:kaccount} gives $20$ factors of
each parity in a typical cover and $40$ of each in an atypical
cover. Substitution into \eqref{eq:cartan} yields
\begin{equation}\label{eq:five}
 C=\begin{pmatrix}
 160&80&160&80&80\\
 80&40&80&40&40\\
 160&80&160&80&80\\
 80&40&80&40&40\\
 80&40&80&40&40
 \end{pmatrix},\qquad
 C\ell=\begin{pmatrix}4000\\2000\\4000\\2000\\2000\end{pmatrix}.
\end{equation}
The $10\times10$ parity-sensitive matrix has four blocks equal to $C/2$.
Both matrices have rank one. The sum of the five cover dimensions
weighted by $\ell$ is $100000=2pqD$, and $\dim A^\#=200000$.\label{end:ex:five}
\end{example}

\section{Projective covers under the two central reductions}\label{sec:comparison}

\begin{lem}\label{lem:operation}
Put $I=\{p^e-1:1\le e<n\}$. For $1\le i\le q-2$ define
\begin{equation}\label{eq:power}
 y_i^{[p]}=\begin{cases}-y_{pi}&i\in I,\\0&i\notin I,\end{cases}
 \qquad w_i=y_i^p-y_i^{[p]} .
\end{equation}
Each $w_i$ is central in $U(\g)$ and homogeneous of degree $2pi$.
The second zero-character reduction is
\begin{equation}\label{eq:small}
 A'=U(\g)/(y_{-1}^q,y_0^p-y_0,w_i\ (1\le i\le q-2)).
\end{equation}
Here $[p]$ denotes the $p$th iterate on the nonnegative even
part in the divided power realization
\cite[formulas (2.6)--(2.7), pp.~6--7]{TT}.
At the same positive indices, the generalized restricted map
$\varphi_{\mathbf s}$ of Definition~\ref{def:algebra} uses the
$q$th iterate.
\end{lem}
\begin{proof}\label{pf:operation}
We compute the iterate to determine the sign in \eqref{eq:power}.
On the divided powers of Lemma~\ref{lem:grading}, the even part
acts faithfully by $y_i\mapsto D_i=x^{(i+1)}D_x$. Set $m=i+1$.
The coefficient $\binom{N}{m}$ in $\FF$ is the
product of the corresponding base-$p$ digit binomials by
$(1+T)^N=\prod_r(1+T^{p^r})^{N_r}$
for $N=\sum_r N_rp^r$.
In particular, $(x^{(m)})^p=0$. If $pm<q$, the coefficient
$\binom{pm}{m}$ in the last multiplication vanishes at the least
significant nonzero digit of $m$. For $pm\ge q$ truncation gives zero.

Set $f=x^{(m)}$. With $f_{1,1}=f$, write
$D_i^a=\sum_{j=1}^a f_{a,j}D_x^j$, taking omitted coefficients to be zero.
Left composition with $fD_x$ gives
\[
 f_{a+1,j}=fD_x(f_{a,j})+f f_{a,j-1}.
\]
Write $f_j=f_{p,j}$. The recurrence gives $f_p=f^p=0$.
In the expansion of $D_i^p(vw)$, each mixed term has
coefficient $\binom pj=0$ in $\FF$ for $0<j<p$. Thus $D_i^p$
is a derivation. The derivation $D_i^p-f_1D_x$ annihilates
$x^{(1)}$ and hence every $x^{(j)}=(x^{(1)})^j/j!$ with $j<p$.
Successive evaluation at $x^{(2)},\ldots,x^{(p-1)}$ gives $f_j=0$
for $2\le j<p$. At step $j$ all lower coefficients of
the difference vanish, $D_x^j x^{(j)}=1$, and all higher derivatives vanish.
We need not assume that $x^{(1)}$ generates the divided
power algebra. Since $D_i x^{(r)}=\binom{r+i}{m}x^{(r+i)}$ for
$r\ge1$ in range, the successive exponents
starting at $1$ are $1+i,\ldots,1+pi$. The product of the coefficients
multiplies $x^{(1+pi)}$
in $D_i^p x^{(1)}$. This iterate vanishes for $pi+1\ge q$.
Otherwise
\begin{equation}\label{eq:digit}
 f_1=\left(\prod_{j=1}^p\binom{1+ji}{m}\right)x^{(pi+1)}.
\end{equation}

Let $e$ be the lowest nonzero digit position of $m$, numbered
from zero, and $d$ the digit there.
If $d>1$ and $e=0$, the factor with $j=p$ in \eqref{eq:digit}
has an upper entry with units digit $1$. If $d>1$ and $e>0$, choose
$2\le j<p$ with $jd=1$ in $\FF$. The digit at $e$ of
$jm-(j-1)$ is zero since the subtraction borrows one unit of $p^e$.
In either case the product vanishes.
Suppose $d=1$ and the next nonzero digit lies at $f>e$. The digit
at $f$ of $1+p(m-1)$ equals the digit at $f-1$
of $m-1$, which is zero. Subtracting one from $m$ changes the
digit at $e$ from one to zero and leaves the zero digits
strictly between $e$ and $f$ unchanged. The factor with $j=p$
vanishes since the digit of $m$ at $f$ is nonzero.
The remaining case is $m=p^e$ with $1\le e<n$. Then $pi+1<q$.
The first factor is one. The digit at $e$ of
$jp^e-(j-1)$ for $2\le j\le p$ is $j-1$. The product of these digits
is $-1$ by pairing inverses in $\Fp^\times$.

The even derivation $\Delta=\operatorname{ad}w_i$ preserves $\g$
by the commutator identity of Lemma~\ref{lem:pbw}.
It vanishes on the even part since $D_i^p$ equals $-D_{pi}$ in the
nonzero case and vanishes otherwise. Write $D_y$ for the image of an even element $y$.
The image of $\Delta y_k$ is $[D_i^p-D_{y_i^{[p]}},D_k]=0$,
since $D_{y_i^{[p]}}$ equals $-D_{pi}$ or zero accordingly.
The action is faithful because the vectors $D_k x^{(1)}=x^{(k+1)}$
are distinct basis vectors.
The derivation identity for the odd square gives
$0=\Delta[z_{-1},z_{-1}]=2[\Delta z_{-1},z_{-1}]$.
The map $z\mapsto[z,z_{-1}]$ is injective on the odd part
by \eqref{eq:lower}, so $\Delta z_{-1}=0$. Applying $\Delta$
to $[z,z_{-1}]$ now gives $\Delta z=0$ for every odd $z$.
This proves centrality. Each nonzero term has degree $2pi$.\label{end:pf:operation}
\end{proof}

\begin{pro}\label{pro:base}
Let $R\subseteq A$ be the central subalgebra generated by the images
of the $w_i$. Put $\rho=q/p$, $s=\rho^{q-2}$,
$pI=\{pi:i\in I\}$ and $J=\{1,\ldots,q-2\}\setminus(I\cup pI)$.
For each $i\in I$ put $\widetilde w_i=w_{pi}-w_i^p$. Then
\begin{equation}\label{eq:parameters}
 R\simeq
 \bigotimes_{i\in I}\frac{\FF [w_i,\widetilde w_i]}{(w_i^q,(\widetilde w_i)^{\rho/p})}
 \ \otimes_{\FF} \
 \bigotimes_{j\in J}\frac{\FF [w_j]}{(w_j^\rho)} .
\end{equation}
All tensor products are over $\FF$. The paired factors occur only
for $n\ge2$. The algebra $R$ is local of dimension $s$, with
maximal ideal $\mathfrak m=(w_1,\ldots,w_{q-2})$ and residue field $\FF$.
Both $A$ and $A^\#$ are free over $R$. Their reductions modulo
$\mathfrak m$ are $A'$ and $(A')^\#$, respectively.
Inflation along $A\to A'$ identifies the simple modules and the
Kac modules of the two reductions and preserves parity.
\end{pro}
\begin{proof}\label{pf:base}
The change of character in
\cite[Proposition 2.3 and Lemma 2.4, p.~8]{TT} fixes zero.
We give the comparison at zero character with the grading
needed below. The central elements $y_{-1}^q,y_0^p-y_0,w_i$
have distinct pure powers as leading words. As in
Lemma~\ref{lem:pbw}, they generate a polynomial algebra over which
$U(\g)$ is free. A basis consists of the ordered PBW words with
exponents below $q$ on $y_{-1}$, below $p$ on all other even
letters and below two on the odd letters. This basis contains $1$.

For $i\in I$ the index $pi$ is at most $q-p$ and divisible by
$p$. No element of $I$ is divisible by $p$, so the pairs are
disjoint. Since $w_i$ is central and $w_{pi}=y_{pi}^p$,
\begin{equation}\label{eq:pairs}
 y_i^q=w_i^\rho-w_{pi}^{\rho/p}\quad(i\in I),\qquad
 y_j^q=w_j^\rho\quad(j\notin I,\ j>0).
\end{equation}
For the first equality, the terms on the right of
$y_i^p=w_i-y_{pi}$ commute. Raising both sides to the power
$\rho=p^{n-1}$ eliminates the mixed terms, and
$y_{pi}^\rho=(y_{pi}^p)^{\rho/p}=w_{pi}^{\rho/p}$.
For the remaining indices the equality follows from $y_j^p=w_j$.
The defining relations of $A$ set these powers equal to zero
and impose $y_{-1}^q=y_0^p-y_0=0$. Freeness and the basis element
$1$ exclude further relations among the central parameters.
In each pair replace $w_{pi}$ by $\widetilde w_i$.
The two relations become $(\widetilde w_i)^{\rho/p}=0$ and
$(\widetilde w_i)^\rho+w_i^q=0$. The first implies
$(\widetilde w_i)^\rho=0$, so the second reduces to $w_i^q=0$.
Conversely, these two pure power relations imply the original
relations upon substitution of $w_{pi}=\widetilde w_i+w_i^p$.
This invertible change of variables yields \eqref{eq:parameters}
and preserves the grading, with $\deg \widetilde w_i=2p^2i$.
Each pair contributes a factor of $q(\rho/p)=\rho^2$ to the dimension.
The $n-1$ pairs and $q-2-2(n-1)$ unpaired indices give dimension
$(\rho^2)^{n-1}\rho^{q-2-2(n-1)}=s$.
For truncation bounds $b_a$, every monomial of total exponent
greater than $\sum_a(b_a-1)$ vanishes. The ideal generated by the
variables is therefore nilpotent, with quotient $\FF$.
A finite geometric sum inverts every element with nonzero
constant term, proving locality. For $n=1$ the ring is $\FF$
and $A=A'$.

The same bounded PBW words form an $R$-basis of $A$.
Reduction modulo $\mathfrak m$ gives \eqref{eq:small}.
The parity operator commutes with $R$, so adjoining it gives the
direct sum of two copies of this free module. Write $N'$ and
$(B^+)'$ for the images of $N$ and $B^+$. The basis yields
all the triangular orders of Lemma~\ref{lem:pbw} for $A'$,
with $N'$ in place of $N$ and $H,U_-$ and $B^-$ unchanged.
In particular,
\begin{equation}\label{eq:primepbw}
 D'=\dim N'=2^{q-1}p^{q-2}=D/s,\qquad \dim A'=2pqD'.
\end{equation}

The nilpotent ideal $\mathfrak m A$ annihilates every simple
module. Otherwise simplicity would imply $S=\mathfrak m S$ and
hence $S=\mathfrak m^a S$ for every $a$, contrary to nilpotence.
Conversely, a simple $A'$-module remains simple under inflation
since the image of the action is unchanged. In $K_0(\lambda)$
each $w_i$ annihilates the inducing line and, by centrality,
the entire induced module. The natural surjection onto the
corresponding induced module over $A'$ is an isomorphism since
both have dimension $2q$. It preserves the grading and the inducing vector.\label{end:pf:base}
\end{proof}

\begin{thm}\label{thm:descent}
Let $W'_0(\eta)=A'\otimes_{B^-}\FF v_\eta$. The projective
covers over $A'$ are the reductions
$P'_0(\lambda)=P_0(\lambda)/\mathfrak mP_0(\lambda)$ with presentations
\begin{equation}\label{eq:primecovers}
\begin{aligned}
 P'_0(\lambda)&\simeq\Pi W'_0(\lambda+1/2) &&(\lambda\text{ typical}),\\
 P'_0(-1/2)&\simeq A'/(A'(y_0-1/2)+A'z_{-1}^2),\\
 P'_0(0)&\simeq A'/(A'y_0+A'(z_{-1}-4Xy_{-1}^{q-1}z_{-1})).
\end{aligned}
\end{equation}
These covers and their parity changes exhaust the indecomposable
projectives in the category with even morphisms. The exact sequences
\begin{equation}\label{eq:primeextensions}
\begin{aligned}
 0&\longrightarrow\Pi W'_0(0)\longrightarrow P'_0(-1/2)
                  \longrightarrow W'_0(1/2)\longrightarrow0,\\
 0&\longrightarrow\Pi W'_0(1/2)\longrightarrow P'_0(0)
                  \longrightarrow W'_0(0)\longrightarrow0
\end{aligned}
\end{equation}
remain nonsplit upon forgetting parity. Reduction preserves the
opposite multiplicities and their parity refinements. Explicitly,
\begin{equation}\label{eq:primereciprocity}
\begin{aligned}
 {}[P'_0(\lambda):\Pi^\epsilon W'_0(\eta)]_{\ev}
 &=[P_0(\lambda):\Pi^\epsilon W_0(\eta)]_{\ev}\\
 &=[\Pi^{\epsilon+1} K_0(\eta-1/2):L_0(\lambda)]_{\ev}.
\end{aligned}
\end{equation}
The dimensions are $\dim P'_0(\lambda)=D'm_\lambda$. For $n>1$ no
nonzero $A'$-module is projective over $A$ under inflation.
\end{thm}
\begin{proof}\label{pf:descent}
We work with ordinary modules or adjoin the parity operator
as in Notation~\ref{not:modules}.
A finite projective is a summand of a finite free module by
splitting a free surjection. Reduction preserves this decomposition
and hence projectivity over the quotient. The cover map to
$L_0(\lambda)$ factors through the reduction. If a proper submodule
of the reduction mapped onto $L_0(\lambda)$, its inverse image
would be a proper submodule of the original cover mapping onto
the same simple module. This proves the cover property.
The classification of simple modules and Lemma~\ref{lem:regular}
give the complete list of covers.
For a left ideal $J_0\subseteq A$, reduction sends $A/J_0$ to
$A'$ modulo the image of $J_0$. With $\pi:A\to A'$ the quotient map,
the kernel of $a+J_0\mapsto\pi(a)+\pi(J_0)$ equals
$(J_0+\mathfrak mA)/J_0=\mathfrak m(A/J_0)$.
This gives \eqref{eq:primecovers} from \eqref{eq:covers}.
The negative algebra retains the power $y_{-1}^{q-1}$.

With positive letters first, the $R$-basis of Proposition~\ref{pro:base}
expresses $A$ as a direct sum of copies of $R\otimes_{\FF} B^-$
as an $(R,B^-)$-bimodule, indexed by the bounded positive words.
Tensoring on the right with $\FF v_\eta$ shows that $W_0(\eta)$
is free over $R$ of rank $D'$ and reduces to $W'_0(\eta)$.
Both sequences in \eqref{eq:extensions} split over $R$ since
their quotients are free. In either sequence let $U$, $V$ and
$W$ denote the three nonzero terms in order. Lifting an
$R$-basis of $W$ gives an $R$-linear section $\tau$ and decompositions
\[
 V=U\oplus\tau(W),\qquad
 \mathfrak mV=\mathfrak mU\oplus\tau(\mathfrak mW).
\]
In particular, $U\cap\mathfrak mV=\mathfrak mU$.
The reduced inclusion is injective and its image equals the
kernel of the reduced projection. This proves exactness without assuming
that reduction is exact in general.
The inclusions send the odd generators to $z_{-1}v$ and
$4y_{-1}^{q-1}z_{-1}\tilde v$, respectively. The cyclic vectors
determine the projections. Simplicity of the ordinary heads
precludes a splitting of either sequence in \eqref{eq:primeextensions}.
The dimension formula follows by counting the opposite factors.

The same basis identifies the restriction of $W'_0(\eta)$ to
$(B^+)'$ with the projective module $(B^+)'\otimes_H \FF v_\eta$.
As in Proposition~\ref{pro:reciprocity}, the first multiplicity
in \eqref{eq:primereciprocity} is independent of the filtration
and equals the dimension of
$\Hom^{\ev}_{(B^+)'}(P'_0(\lambda),\Pi^\epsilon L^0_0(\eta))$.
Every $B^+$-map from $P_0(\lambda)$ to this line vanishes on
$\mathfrak mP_0(\lambda)$ since $\mathfrak m\subset B^+$
annihilates the line. Precomposition with the quotient map
identifies the Hom spaces before and after reduction. Its inverse
sends $f$ to $\bar v\mapsto f(v)$, which is well defined by
the preceding vanishing. Equation~\eqref{eq:reciprocity} gives
the stated formula. Summation over $\epsilon=0,1$ gives the
total multiplicity.

Every projective in either category over $A$ is a direct summand
of a free $R$-module. Every finite projective over $R$ is free.
Lifts of a basis modulo $\mathfrak m$ define a map from
a free module whose cokernel vanishes by nilpotence of $\mathfrak m$.
The map splits, and its kernel vanishes modulo $\mathfrak m$.
Nilpotence then forces the kernel to vanish. For $n>1$ we have
$s>1$ and hence $\mathfrak m\ne0$. No nonzero free $R$-module is
annihilated by $\mathfrak m$, whereas every inflated module is.\label{end:pf:descent}
\end{proof}

\begin{lem}\label{lem:layers}
Write $[d]_T=\sum_{a=0}^{d-1}T^a$ for a positive integer $d$.
The central order of a nonzero $r\in R$ is the largest $j$
with $r\in\mathfrak m^j$. Let $z$ record this order and $t$ the
auxiliary degree. With the paired product omitted for $n=1$, set
\begin{equation}\label{eq:hilbert}
 \mathcal H(z,t)=
 \prod_{i\in I}[q]_{zt^{2pi}}[\rho/p]_{zt^{2p^2i}}
 \prod_{i\in J}[\rho]_{zt^{2pi}} .
\end{equation}
For $j\ge0$ put $H_j(t)=[z^j]\mathcal H(z,t)$ and $h_j=H_j(1)$.
Then $H_j(t)$ is the graded dimension of
$\mathfrak m^j/\mathfrak m^{j+1}$. With the generator degrees
of \eqref{eq:degrees}, multiplication gives a graded $A'$-isomorphism
\begin{equation}\label{eq:layers}
 (\mathfrak m^j/\mathfrak m^{j+1})\otimes_{\FF} P'_0(\lambda)
 \ \simeq\ G_{j,\lambda}
 :=\mathfrak m^jP_0(\lambda)/\mathfrak m^{j+1}P_0(\lambda) .
\end{equation}
Here $A'$ acts on the second tensor factor. Forgetting the integer
grading yields $h_j$ copies of $P'_0(\lambda)$ with unchanged parity.
\end{lem}
\begin{proof}\label{pf:layers}
The variables in \eqref{eq:parameters}, namely $w_i,\widetilde w_i$
for $i\in I$ and $w_j$ for $j\in J$, generate $\mathfrak m$
since $w_{pi}=\widetilde w_i+w_i^p$. Its $j$th power is spanned
by the bounded monomials of total exponent at least $j$.
Those of total exponent $j$ form a basis of the layer.
Their auxiliary degrees yield \eqref{eq:hilbert}, with the
factor $[1]_T=1$ for each vanishing variable. The powers of a
variable of bound $b_a$ and degree $d_a$ contribute
$\sum_{u=0}^{b_a-1}z^u t^{d_au}$. Multiplying these factors gives
\[
 H_j(t)=\sum_{\substack{0\le u_a<b_a\\\sum_a u_a=j}}
              t^{\sum_a d_au_a}.
\]
Increasing the exponents successively up to their bounds realizes
every $j$ from $0$ to $\sum_a(b_a-1)$. All higher layers vanish.
All degrees are divisible by $2p$, and the variables are even
of weight zero.

Multiplication sends the tensor represented by $r\in\mathfrak m^j$
and $v\in P_0(\lambda)$ to the class of $rv$. Changing either lift
alters the product by an element of $\mathfrak m^{j+1}P_0(\lambda)$.
Centrality ensures linearity for the quotient action, and degrees
add under multiplication. In an $R$-basis of $P_0(\lambda)$,
which exists by the proof of Theorem~\ref{thm:descent}, the map
is a direct sum of identity maps on $\mathfrak m^j/\mathfrak m^{j+1}$.
For any such basis $e_1,\ldots,e_d$, the residue classes form a
basis of $P'_0(\lambda)$, and $\sum_i r_i e_i$ lies in
$\mathfrak m^{j+1}P_0(\lambda)$ precisely when each $r_i$ lies in
$\mathfrak m^{j+1}$. This proves injectivity. Every class has
a representative of this form with $r_i\in\mathfrak m^j$, proving
surjectivity. The map is homogeneous independently of the basis.
The resulting isomorphism gives
\begin{equation}\label{eq:layersize}
 \dim G_{j,\lambda}=h_jD'm_\lambda,\qquad
 \sum_{j\ge0}h_j=\mathcal H(1,1)=s .
\end{equation}\label{end:pf:layers}
\end{proof}

\begin{thm}\label{thm:comparison}
Put $M'=D'/(2pq)=2^{q-2}p^{q-3-n}$ and
$B=\{p^a:0\le a<n\}$. Define
\begin{equation}\label{eq:smallpoly}
 T'(t)=\prod_{\substack{1\le i\le q-2\\i\notin B}}[p]_{t^{2i}}
          \prod_{i=1}^{q-2}(1+t^{2i+1}).
\end{equation}
The covers $P'_0(\lambda)$ and the layers $G_{j,\lambda}$ admit
graded Kac filtrations. For $P'=P'_0(\lambda)$ set
$(P')^{\ge r}=A'(\bigoplus_{j\ge r}P'_j)$ and
$a_r(P')=\dim_{\FF}(P'/xP')_r$. Then
\begin{equation}\label{eq:primedegreepiece}
 (P')^{\ge r}/(P')^{\ge r+1}
       \simeq \mathcal K_\lambda(r)^{\oplus a_r(P')}.
\end{equation}
Let $F'_\lambda(t)$ and $F_{j,\lambda}(t)$ record the highest degrees
of the Kac factors of the cover and the layer, respectively. Then
\begin{equation}\label{eq:jointflags}
\begin{aligned}
 F'_\lambda(t)&=T'(t)s_\lambda(t),\\
 \sum_{j\ge0} z^j F_{j,\lambda}(t)&=\mathcal H(z,t)F'_\lambda(t),\\
 F_\lambda(t)&=\mathcal H(1,t)F'_\lambda(t),
\end{aligned}
\end{equation}
where $F_\lambda,s_\lambda$ are as in the proof of
Theorem~\ref{thm:count}. For $\epsilon=0,1$ one has
\begin{equation}\label{eq:primemult}
\begin{aligned}
 {}[P'_0(\lambda):\Pi^\epsilon K_0(\nu)]_{\ev}
 &=\frac{M'}{2}m_\lambda,\\
 [P'_0(\lambda):\Pi^\epsilon L_0(\mu)]_{\ev}
 &=\frac{M'}{2}m_\lambda m_\mu .
\end{aligned}
\end{equation}
For $G_{j,\lambda}$ both multiplicities are multiplied by $h_j$,
and for $P_0(\lambda)$ by $s$. In the order of Theorem~\ref{thm:cartan},
\begin{equation}\label{eq:primecartan}
 C'=M'mm^{\mathsf T}=\frac{C}{s},\qquad
 C'_{\ev}=\frac12\begin{pmatrix}C'&C'\\C'&C'\end{pmatrix}
         =\frac{C_{\ev}}s .
\end{equation}
Both matrices have rational rank one. Over $A'$, the ordinary
category and the supermodule category with even maps each have one block.
\end{thm}
\begin{proof}\label{pf:comparison}
For $s>1$, reduction modulo $\mathfrak m$ does not preserve a
Kac filtration term by term. It preserves the dimension of each
Kac module and divides the dimension of the cover by $s$.

The grading on $P'_0(\lambda)$ is inherited from $P_0(\lambda)$.
The component of degree $r$ has weight $\lambda+r/2$ and parity
$r\bmod2$. The algebra $A'$ is free as a left module over
$U_-=\FF [z_{-1}]/(z_{-1}^{2q})$ by Proposition~\ref{pro:base}.
Its projective covers restrict to free modules over this ring.
As in Proposition~\ref{pro:flags}, homogeneous lifts of a
homogeneous basis of $P'/xP'$ form a $U_-$-basis $v_i$ of degrees $r_i$.
The string basis in degree $j$ consists of the vectors
$x^{r_i-j}v_i$ with $0\le r_i-j\le c$. Since $(B^+)'$
preserves the sum of the components of degrees at least $r$
and $A'=U_-(B^+)'$, we obtain
\[
 (P')^{\ge r}=\bigoplus_{r_i\ge r}U_-v_i .
\]
Applying $U_-$ to these components gives the inclusion from left
to right. The reverse inclusion follows from $v_i\in P'_{r_i}$.
Only the strings with $r_i=r$ survive in the successive quotient.
The elements of strictly positive degree annihilate each surviving
generator, which generates the entire free string. The map from
$\mathcal K_\lambda(r)$ onto this string is bijective on the
$2q$ basis vectors. This identifies the quotient, and refining
the direct sums yields a Kac filtration.
In particular, $F'_\lambda(t)=\sum_r a_r(P')t^r$.
Each step splits over $B^-$ since the Kac factors restrict to
modules induced from $H$. In any Kac filtration, reduction modulo
$z_{-1}$ recovers the multiplicities by parity and weight.

In the PBW product for $N'$, each even factor has length $p$.
All indices in $B$ lie between $1$ and $q-2$. The generators
$z_0$ and $y_{p^a}$ for $0\le a<n$ contribute the factor
\begin{equation}\label{eq:radix}
 (1+t)\prod_{a=0}^{n-1}[p]_{t^{2p^a}}
       =(1+t)[q]_{t^2}=[2q]_t=S(t).
\end{equation}
The first equality follows from the unique expansion
$j=\sum_{a=0}^{n-1}j_a p^a$ with $0\le j_a<p$ for each
$0\le j<q$. Choosing exponent $j_a$ in the corresponding
factor gives $t^{2j}$ exactly once. Multiplication by $1+t$
produces both $t^{2j}$ and $t^{2j+1}$.
The remaining factors give \eqref{eq:smallpoly}. The maps in
\eqref{eq:primeextensions} retain their original degrees.
The opposite factors therefore give graded character
$t^{-c}S(t)T'(t)s_\lambda(t)$, while the Kac filtration gives
$t^{-c}S(t)F'_\lambda(t)$. Cancellation in $\Z[t,t^{-1}]$
proves the first equality in \eqref{eq:jointflags}.
The same cancellation shows that the polynomial is independent
of the graded Kac filtration for any layer or cover admitting one.

By \eqref{eq:layers}, each basis monomial of central order $j$ and
degree $d$ contributes a copy of $P'_0(\lambda)$ shifted up by $d$
degrees. Its Kac filtration contributes $t^d F'_\lambda(t)$.
Summing over the monomials proves the second equality in
\eqref{eq:jointflags}. All terms of these filtrations are
annihilated by $\mathfrak m$, and their Kac factors inflate to the
original Kac modules. The inverse images of the filtrations in
successive central layers form a graded Kac filtration of
$P_0(\lambda)$. Setting $z=1$ proves the last equality.

The PBW products also yield this specialization directly.
For $i\in I$ set $u=t^{2pi}$. The factor of $\mathcal H(1,t)$
corresponding to this pair satisfies
\[
 [q]_u[\rho/p]_{u^p}
 =\frac{(1-u^q)(1-u^\rho)}{(1-u)(1-u^p)}
 =[\rho]_u[\rho]_{u^p}.
\]
Thus $\mathcal H(1,t)=\prod_{i=1}^{q-2}[\rho]_{t^{2pi}}$,
also for $n=1$ when each factor is one. For $v=t^{2i}$,
the identity $[p]_v[\rho]_{v^p}=[q]_v$ follows from division of the
exponent by $p$. Applying it to all positive even
letters gives $\mathcal H(1,t)\ch_t N'=\ch_t N$. Cancelling $S(t)$ yields
$\mathcal H(1,t)T'(t)=T(t)$.

The factors with indices $2$ and $1$ for $y_2,z_1$ remain in $T'(t)$.
Their product $[p]_{t^4}(1+t^3)$ represents
each residue modulo $2p$ once. Since $T'(1)=D'/(2q)=pM'$ and
$s_\lambda(1)=m_\lambda$, the correspondence of degrees with
weights and parities in Theorem~\ref{thm:count} gives
the first formula in \eqref{eq:primemult}. The inequality
$q\ge n+4$ follows by induction on $n$ and implies that $M'$ is
an even integer. The base case follows from $p\ge5$, and
$p^{n+1}\ge5(n+4)\ge n+5$ gives the induction step.
Each residue occurs $T'(1)s_\lambda(1)/(2p)=M'm_\lambda/2$ times.
Refining the filtration by \eqref{eq:kac} gives the second formula.
Up to parity each simple occurs $m_\mu$ times among the Kac
modules, and the two parity shifts occur equally often.
The central monomials shift degrees by multiples of $2p$, so
\eqref{eq:layersize} gives the two scaling factors.

Summing over the parities and shifting the rows gives \eqref{eq:primecartan}.
The ranks and block assertions follow from the positive outer
products as in Theorem~\ref{thm:cartan}. Dividing the identities
in \eqref{eq:dimensions} involving Cartan matrices by $s$ gives
\begin{equation}\label{eq:primedim}
\begin{aligned}
 C'\ell&=D'm,&\ell^{\mathsf T}C'\ell&=2pqD',\\
 C'_{\ev}\ell_*&=D'm_*,&
 \ell_*^{\mathsf T}C'_{\ev}\ell_*&=4pqD'.
\end{aligned}
\end{equation}
These identities give the dimensions of the covers and of
the two regular modules.\label{end:pf:comparison}
\end{proof}

\begin{cor}\label{cor:central}
Up to degree shifts, the layer of order one consists of $h_1$ copies of
$P'_0(\lambda)$, where
\begin{equation}\label{eq:cotangent}
 h_1=\begin{cases}
 0&n=1,\\ q-3&n=2,\\ q-2&n\ge3.
 \end{cases}
\end{equation}
For $n>1$ neither $P_0(\lambda)$ nor $\Pi P_0(\lambda)$ is uniserial.
For every $n$ one has $\mathfrak mP_0(\lambda)\subsetneq\rad P_0(\lambda)$.
\end{cor}
\begin{proof}\label{pf:central}
The coefficient of $z$ in \eqref{eq:hilbert} at $t=1$ receives
a contribution of one from each factor $[b]_z$ with $b>1$.
For $n=1$ we have $I=\varnothing$ and $\rho=1$, so all factors
equal one. For $n\ge2$ each of the $q-2-2(n-1)$ unpaired
variables contributes one, as does each of the $n-1$ variables
$w_i$ for $i\in I$. For $n=2$ only $\widetilde w_{p-1}$ vanishes,
since $\rho/p=1$, giving $(q-4)+1=q-3$.
For $n\ge3$ each of the remaining $n-1$ paired variables contributes
one, giving $q-2-2(n-1)+2(n-1)=q-2$.
The central ring alone thus determines the cotangent dimension
in the proof of \cite[Corollary 6.4, p.~30]{TT}.
The self-extension calculation there concerns maximal height.

For $n>1$ at least two summands of $G_{1,\lambda}$ are nonzero.
Let $\pi:\mathfrak mP_0(\lambda)\to G_{1,\lambda}$ be the quotient
map and choose distinct summands $U,V$ corresponding to two
homogeneous central monomials. Both $\pi^{-1}(U)$ and
$\pi^{-1}(V)$ contain $\mathfrak m^2 P_0(\lambda)$.
An inclusion in either direction would induce the corresponding
inclusion between $U$ and $V$ under $\pi$, contradicting
$U\cap V=0$ and $U,V\ne0$. Parity reversal preserves the
incomparability of these submodules.
The ideal $\mathfrak m$ annihilates the head, and the radical
is the kernel of the cover map. The quotient by $\mathfrak mP_0(\lambda)$
has dimension $D'm_\lambda\ge 2^{q-1}p^{q-2}>2q$ for $q\ge5$.
The inequality $2^{q-1}>2q$ holds for $q=5$ and is preserved
when $q$ increases by one. Since the head has dimension
$\ell_\lambda\le2q$, the kernel of the induced surjection
$P'_0(\lambda)\to L_0(\lambda)$ has positive dimension
$D'm_\lambda-\ell_\lambda$. This kernel equals
$\rad P_0(\lambda)/\mathfrak mP_0(\lambda)$, proving strict
inclusion even for $n=1$.\label{end:pf:central}
\end{proof}

The preceding argument uses the first positive central layer.
The degree filtration also applies when $\mathfrak m=0$.
Write $\mathbf 1_E$ for the indicator of a condition $E$.

\begin{cor}\label{cor:width}
Let $P=P_0(\lambda)$ over $A$ or $P=P'_0(\lambda)$ over $A'$.
Put $k=(q-3)/2$, $h=\lfloor k/2\rfloor$ and $r_*=(q-3)(q-1)$.
For every $n\ge1$ the multiplicities in the degree filtration satisfy
\[
\begin{aligned}
 a_7(P)&=2+\mathbf 1_{\lambda=-1/2},\\
 a_8(P)&=2+\mathbf 1_{q>5}+2\mathbf 1_{\lambda=-1/2},\\
 a_{r_*}(P)&\ge 3^h2^{k-h}\ge 2^k,\\
 \min\{r:a_r(P)\ge2\}&=
 \begin{cases}4&\lambda=-1/2,\\7&\lambda\ne-1/2.\end{cases}
\end{aligned}
\]
In particular, $P$ has a graded subquotient containing a direct sum
of at least $3^h2^{k-h}$ copies of
$K_0(\lambda+3/2)\langle r_*\rangle$.
Each such cover and its parity change contain infinitely many
pairwise incomparable graded submodules. No indecomposable
projective over either algebra is therefore uniserial, even
after forgetting both gradings.
\end{cor}
\begin{proof}\label{pf:width}
Set $U(t)=T(t)$ for $A$ and $U(t)=T'(t)$ for $A'$.
Proposition~\ref{pro:flags} and Theorems~\ref{thm:count}
and~\ref{thm:comparison} give
\[
 a_r(P)=[t^r]U(t)s_\lambda(t),\qquad
 P^{\ge r}/P^{\ge r+1}\simeq
       \mathcal K_\lambda(r)^{\oplus a_r(P)} .
\]
We compute the coefficients in $\Z$. In $U(t)$ an even letter
$y_i$ contributes multiples of $2i$ subject to the PBW bound,
and an odd letter $z_j$ contributes either zero or $2j+1$.
The indices of even letters start at $2$ and those of odd letters at $1$.
The additional indices omitted in $T'$, namely $p^a$ with $a\ge1$,
are at least five and do not affect degrees seven and eight.

The purely even monomials of degree eight are $y_2^2$ and,
when available, $y_4$. The latter occurs for $4\le q-2$,
equivalently $q>5$.
The only monomial involving odd letters is $z_1z_2$, since
the two smallest distinct odd degrees are $3$ and $5$.
The monomials of degree seven are $z_3$ and $y_2z_1$.
Three odd letters have degree at least $3+5+7$, and a letter
of degree five leaves a remainder of two, which is unattainable.
The letter $z_3$ occurs even for $q=5$. Hence
\[
 [t^8]U(t)=2+\mathbf 1_{q>5},\qquad [t^7]U(t)=2 .
\]
The nonconstant monomials below degree seven are $z_1,y_2,z_2,y_3$.
Their respective degrees are $3,4,5,6$. The odd letter $z_1$ occurs
at most once in a monomial, so the least possible degree of a
product of two letters is seven. Thus
\[
 U(t)\equiv1+t^3+t^4+t^5+t^6+2t^7+
 (2+\mathbf1_{q>5})t^8\pmod{t^9}.
\]
Since $c\ge9$, neither $s_0=1+t^c$ nor the typical factor $1$
changes these coefficients. For $\lambda=-1/2$, multiplication
by $1+t$ adds the preceding coefficient, increasing the
coefficients in degrees seven and eight by one and two,
respectively. The coefficients in degrees zero through four
are then $1,1,0,1,2$. This proves the two low-degree formulas
and determines the least degree with a repeated summand.
In degree eight the highest vectors are even and the multiplicity
at $-1/2$ is at least four. This degree equals $r_*$ when $q=5$.

Put $k=(q-3)/2$. For each of the $k$ indices $i=2,4,\ldots,2k$, choose one of
\[
 y_i^2,\qquad z_{i-1}z_i .
\]
Both monomials have degree $4i$ since $(2i-1)+(2i+1)=4i$.
Every such $i$ lies outside $B$ because $p$ is odd.
The exponent two is below both PBW bounds $p$ and $q$.
The pairs of indices of odd letters are disjoint, and the largest
index is $q-3$. The $2^k$ choices therefore give distinct
exponent tuples, each of degree
\[
 \sum_{j=1}^k4(2j)=4k(k+1)=(q-3)(q-1)=r_* .
\]
This proves the lower bound $2^k$. For $2i\le q-2$ there is
a third choice, $y_{2i}$, of the same degree $4i$. Writing
$i=2j$ shows that exactly $\lfloor(q-2)/4\rfloor=\lfloor k/2\rfloor=h$
indices admit this choice. Each new index is even and lies
outside $B$. The exponent of $y_d$ is at most three, below
both $p$ and $q$. It receives a contribution of two from the
choice of $y_d^2$ at index $d$ and one from the choice of $y_d$
at index $d/2$. Absent indices contribute zero.
Division of the exponent by two recovers the second choice
from the remainder and the first from the quotient. At every
index with neither even choice, the pair of odd letters must
have been chosen. The exponent tuple thus determines all choices.
These choices concern the PBW product and require no reordering
of words. Together with the constant term of $s_\lambda(t)$
they contribute $3^h2^{k-h}$, strictly more than $2^k$ for $q\ge7$.
The degree $r_*$ is even, and $r_*/2=(q^2-4q+3)/2$
reduces to $3/2$ in $\FF$, giving the asserted weight and parity.

The exponent tuples determine multiplicities. The direct sum in
the displayed subquotient yields the required submodules.
At $r=8$ identify two of its summands with $K\oplus K$,
where $K=\mathcal K_\lambda(8)$. For $\alpha\in\FF$ let
$D_\alpha=\{(v,\alpha v):v\in K\}$ in these two coordinates,
with all other coordinates zero. Each $D_\alpha$ is a graded
submodule since the two actions agree. For $\alpha\ne\beta$,
equality of two such pairs implies $(\alpha-\beta)v=0$.
Thus $D_\alpha\cap D_\beta=0$, so neither nonzero submodule
contains the other. Their inverse images under
$P^{\ge8}\to P^{\ge8}/P^{\ge9}$ are pairwise incomparable in $P$.
The field is infinite since it is algebraically closed.
Forgetting the gradings or reversing parity preserves invariance
and incomparability. Theorems~\ref{thm:covers}
and~\ref{thm:descent} account for all covers.
\end{proof}

\begin{example}\label{ex:central}
For $p=q=5$ we have $s=1$ and $\mathcal H=1$. Both reductions
yield the covers and matrices of Example~\ref{ex:five}.
Here $r_*=8$ and
$T=T'=[5]_{t^4}[5]_{t^6}(1+t^3)(1+t^5)(1+t^7)$.
The terms $t^4t^3$ and $t^7$ give a coefficient of two in degree
seven. In degree eight, $t^8$ from the first factor and
$t^3t^5$ from the odd factors again give two. Thus $a_8=4$ at
$\lambda=2$ and $a_8=2$ at every other weight.

For $p=5$ and $n=2$ we have $q=25$, $\rho=5$, $I=\{4\}$ and
$w_{20}=w_4^5$. The element $w_{20}$ has central order five
since it is the fifth power of a variable of bound $25$ in
\eqref{eq:parameters}. The remaining $21$ independent variables
have bound five. In particular,
\begin{equation}\label{eq:twentyfive}
 \mathcal H(z,1)=[25]_z[5]_z^{21},\qquad
 s=5^{23},\quad h_1=22,\quad h_2=253 .
\end{equation}
The $109$ nonzero layers range from order zero to
$24+21\cdot4=108$. All monomials of central order two in the $22$
variables survive, giving $\binom{23}{2}=253$.
Here $D'=2\cdot10^{23}$, $M'=8\cdot10^{20}$ and
$\dim A'=5\cdot10^{25}$. At the trivial weight,
\[
 \dim P'_0(0)=4\cdot10^{23},\qquad
 [P'_0(0):L_0(0)]_{\ev}=2M'=16\cdot10^{20}.
\]
For the layer of order one in $P_0(0)$ both values are multiplied
by $22$, and for the whole cover by $5^{23}$.\label{end:ex:central}
\end{example}

\subsection*{Composition classes by induction in stages}
Comparing the composition factors of opposite inductions and
Kac modules also explains the block calculation in the
restricted case. In this subsection $[V]$ denotes the class in the
Grothendieck group of supermodules with even morphisms and no
integer grading.
In particular, $[V]=[U]+[V/U]$ for any submodule $U$.
By Section~\ref{sec:prelim}, simple classes generate by additivity.
Each coefficient is recovered by a composition multiplicity,
which proves independence over $\Z$.

\begin{pro}\label{pro:stages}
Let $\mathcal A=A$ or $A'$, and take $(b,M_{\mathcal A})=(q,M)$
or $(p,M')$, respectively. Denote the corresponding opposite
induction by $W_{\mathcal A}(\eta)$. For every $\eta\in\Fp$,
\[
 [W_{\mathcal A}(\eta)]=
 \frac{M_{\mathcal A}}2\sum_{\nu\in\Fp}
              \bigl([K_0(\nu)]+[\Pi K_0(\nu)]\bigr).
\]
For $n=1$, forgetting parity gives the coefficient
$2^{p-2}p^{p-4}$ multiplying $\sum_\nu[K_0(\nu)]$.
\end{pro}
\begin{proof}\label{pf:stages}
We adapt the comparison in the proof of
\cite[Proposition 2.3, p.~148]{Ou} to retain both truncation
lengths and parity. Write $h=y_0$, $x=z_{-1}$, $u=z_0$ and let
$E$ be the subalgebra of $\mathcal A$ generated by $h,x,u$.
By \eqref{eq:brackets}, its relations include
\[
\begin{aligned}
 xu+ux&=h,& [h,u]&=u/2,& [h,x]&=-x/2,\\
 u^2&=y_1,& 2x^2&=y_{-1},& h^p&=h .
\end{aligned}
\]
Thus $x^{2q}=u^{2b}=0$ since $1\notin I$.
In the Lie subalgebra spanned by $y_{-1},h,y_1,x,u$, set
$(e,f,H_0,E_+,E_-)=(y_1,-2y_{-1},2h,u,2x)$.
The even brackets are $[e,f]=H_0$, $[H_0,e]=2e$ and
$[H_0,f]=-2f$. The preceding identities and \eqref{eq:lower} give
\[
\begin{aligned}
 {}[H_0,E_\pm]&=\pm E_\pm,& [e,E_-]&=-E_+,& [f,E_+]&=-E_-,\\
 [E_+,E_-]&=H_0,& [E_+,E_+]&=2e,& [E_-,E_-]&=-2f .
\end{aligned}
\]
Here $[e,E_+]=[f,E_-]=0$ since the even generators in these
brackets are scalar multiples of the corresponding odd squares.
These relations identify the Lie subalgebra with
$\mathfrak{osp}(1|2)$ in the normalization of
\cite[Section 6.1]{WZ}. The restricted strings appear in
\cite[Sections 6.2 and 6.5]{WZ}.

For $n=1$ the even generators satisfy $e^p=f^p=0$ and $H_0^p=H_0$,
realizing the restricted structure of \cite[Section 6.1]{WZ}.

Let $E^-$ and $E^+$ be the subalgebras generated by $h,x$ and
$h,u$, respectively, so that $E^-=B^-$. By PBW, the words
$u^i h^j x^k$ with $0\le i<2b$, $0\le j<p$, $0\le k<2q$
form a basis of $E$. The odd squares give the even letters
$y_1,y_{-1}$ up to nonzero scalars, and reordering uses only brackets in this subalgebra.
Reversing the three factors also gives a basis.
Placing the complementary letters first
shows that $\mathcal A$ is free as a right $E$-module.

Induce from $E^-$ on an even vector $v$ of weight $\eta$
annihilated by $x$, and from $E^+$ on an even vector $w$ of
weight $-\eta$ annihilated by $u$. Denote the induced $E$-modules
by $V^-$ and $V^+$, respectively. Their bases consist of $u^jv$
for $0\le j<2b$ and $x^jw$ for $0\le j<2q$. The corresponding
weights are $\eta+j/2$ and $-\eta-j/2$, and the parity is
$j\bmod2$ in both cases. The relations $xu=h-ux$ and $ux=h-xu$
give, for $j\ge1$,
\[
 xu^jv=c_j u^{j-1}v,\qquad ux^jw=-c_j x^{j-1}w,
 \qquad c_{j+1}=\eta+j/2-c_j,\quad c_0=0 .
\]
The recurrence follows from $xu^{j+1}v=hu^jv-u(xu^jv)$.
On the second string, $ux^{j+1}w=h x^jw-x(ux^jw)$ gives the
opposite coefficient. Subtracting consecutive recurrences yields
$c_{j+2}=c_j+1/2$, so
\[
 c_{2i}=i/2,\qquad c_{2i+1}=\eta+i/2 .
\]
All $c_{2mp}$ vanish, so the corresponding tails are submodules.
The successive quotients are strings of length $2p$ with the same
weights, parities and coefficients.

Consider one such string of each sign, indexed from zero.
Let $0\le a<p$ represent $-2\eta$ in $\Fp$.
The only interior zero of $c_j$ is $j_0=2a+1$.
By the truncated polynomial argument of Proposition~\ref{pro:strings}
applied to the forward operator $u$ or $x$, every submodule is a
tail. A nonzero proper tail is stable under the other operator
precisely when it begins at this zero. For either sign, the head
and the proper nonzero tail are simple of dimensions $2a+1$
and $2p-2a-1$, respectively.

In the first string the $u$-annihilated lines of the head and
tail are spanned by the classes of $u^{2a}v$ and
$u^{2p-1}v$, respectively. In the second string the generators
are $w$ and $x^{2a+1}w$. The head vectors are even of weight
$\eta+a=-\eta$, and the tail vectors are odd of weight
$\eta+(2p-1)/2=-\eta-(2a+1)/2=\eta-1/2$.
Successive powers of $x$ applied to these vectors give bases
since all the required interior coefficients are nonzero.
The maps matching the corresponding bases intertwine $x$ and
$h$. They also intertwine $u$ by induction using $ux=h-xu$,
starting with the vectors annihilated by $u$. This gives even
isomorphisms between the corresponding simple modules.
For $a=0$ the head is a line, and for $a=p-1$ the tail is a line.
When $2a+1=p$, both dimensions equal $p$ and the highest
weights coincide. The parities distinguish the two factors.
The multiplicities of this pair of classes are $b/p$ and $q/p$,
respectively. Hence
\[
 q[V^-]=b[V^+] .
\]

By right freeness, induction to $\mathcal A$ is exact and sends
$V^-$ to $W_{\mathcal A}(\eta)$ via
$a_1\otimes(a_2\otimes v)\mapsto a_1a_2\otimes v$, with inverse
$a_1\otimes v\mapsto a_1\otimes(1\otimes v)$. For $V^+$ set
$\mathcal B=B^+$ or $(B^+)'$ and let $\FF w$ be the inducing
$E^+$-line. Multiplication and insertion of $1$ give
\[
 \mathcal A\otimes_E V^+
 \simeq\mathcal A\otimes_{E^+}\FF w
 \simeq\mathcal A\otimes_{\mathcal B}
          (\mathcal B\otimes_{E^+}\FF w).
\]
Balancing over the intermediate algebra moves the coefficient
to the outer tensor factor.
The intermediate module $\mathcal B\otimes_{E^+}\FF w$ has a
PBW basis of monomials applied to $w$, with exponents on
$y_2,\ldots,y_{q-2}$ below $b$ and those on
$z_1,\ldots,z_{q-2}$ below two.
Filter by the sums of components of degrees at least $d$.
The positive generators annihilate each successive quotient,
which decomposes into homogeneous weight lines.
Fix all exponents except those of $y_2,z_1$.
The two possible exponents of $z_1$ give opposite parities. In either
case multiplication by $y_2$ adds two to the weight, so each
weight occurs $b/p$ times. The number of lines
of each weight and parity is
\[
 L=b^{q-4}2^{q-3}(b/p).
\]
By PBW, induction from $\mathcal B$ to $\mathcal A$ is exact
and sends these lines to the corresponding Kac modules. Thus
\[
 q[W_{\mathcal A}(\eta)]
 = bL\sum_{\nu\in\Fp}([K_0(\nu)]+[\Pi K_0(\nu)]) .
\]
The coefficient $bL/q=2^{q-3}b^{q-2}/(pq)=M_{\mathcal A}/2$
is integral. The inequality $p^n\ge n+4$ follows by induction
from $p\ge5$ and $5(n+4)\ge n+5$. Hence
\[
 M'/2=2^{q-3}p^{q-3-n}\in\Z,\qquad M/2=(q/p)^{q-2}M'/2 .
\]
The difference between the two sides of the asserted formula
is annihilated by $q$ and therefore vanishes in the free abelian
group. For $b=q=p$, forgetting parity doubles the coefficient to
$2^{p-2}p^{p-4}$.
\end{proof}

\subsection*{The restricted comparison and the scope of the formula}
We verify the hypotheses of \cite[Proposition 2.3, p.~148]{Ou}
for $n=1$. In the derivation realization the even algebra has the
usual restricted map. For $q=p$ the divided powers through degree
$p-1$ are ordinary powers divided by the corresponding factorials.
Each derivation of $\FF[X]/(X^p)$ is determined by its value on
$X$ and is therefore a multiple of $D_X$ in the even algebra.
The binomial theorem implies that the $p$th iterate of a
derivation is a derivation. In the faithful realization of
Lemma~\ref{lem:grading}, the $p$th power of each even basis
operator agrees with its prescribed image.
$Y_{x^{(0)}}^p=0$, the operator corresponding to $x^{(1)}$ is
diagonal with eigenvalues in $\Fp$, and each $Y_{x^{(i+1)}}$
with $i>0$ raises the divided power index by $i$.
Closure under powers of sums follows by formal differentiation.

For even operators $X_1,X_2$ set $Z=tX_1+X_2$. Differentiation
in $\FF[t]$ gives
\[
 \frac{d}{dt}Z^p=\sum_{j=0}^{p-1}Z^{p-1-j}X_1 Z^j
 =(\operatorname{ad} Z)^{p-1}X_1
\]
since $(-1)^j\binom{p-1}{j}=1$ in $\FF$.
The coefficient of $t^i$ in $Z^p$ for $1\le i<p$ equals the
coefficient of $t^{i-1}$ on the right divided by $i$.
The even image is therefore closed under $p$th powers.
Restriction to the divided power subspace identifies this operation
with the usual restricted map on the even part. Taking commutators
with the odd image gives the restricted identity there as well.
The same differentiation in $U(\g)[t]$ shows that the basis
relations suffice. The mixed coefficients are the same iterated
brackets as in the faithful realization, so for $C(X)=X^p-X^{[p]}$
in $U(\g)$ we obtain
\[
 C(X_1+X_2)=C(X_1)+C(X_2),\qquad C(aX)=a^pC(X)
 \quad(a\in\FF).
\]
The second equality follows by scaling both powers. The ideal
generated by the basis relations contains all $C(X)$, giving
$A=A'=u(\g)$ in this case.

The only even basis vector of weight zero is $y_0$ since
$-1\le i\le p-2$. Hence $\FF y_0$ is a self-centralizing maximal
torus in the even part. It stabilizes the negative and positive
parts of the auxiliary grading. Both parts are restricted and
$p$-nilpotent. Their even elements strictly lower or raise the
divided power index, respectively, so their $p$th powers vanish.
The classical subalgebra $\mathfrak{osp}(1|2)$ above contains
the torus and has the same negative part. Its positive part
$\FF y_1\oplus\FF z_0$ is its intersection with the positive
part of $\g$. The same calculation of mixed terms proves that its
even part is closed under restricted powers. The basis relations
again suffice, and the PBW basis of $E$ gives the identification
$E=u(\mathfrak{osp}(1|2))$. Among the complementary letters,
$y_2$ has nonzero weight two and supplies the required independent
weight. The calculation with the two strings verifies the
required bijection $\eta\mapsto-\eta$.
The exponents in Ou's formula are $(p-2)-1-1=p-4$ and $(p-1)-1=p-2$.
Combining the two parities gives the coefficient in
Proposition~\ref{pro:stages} and the block assertion of
\cite[Corollary 2.5, p.~149]{Ou}. In the category with even
morphisms, the block assertion follows from positivity of the
individual Cartan entries in \eqref{eq:entries} and \eqref{eq:primemult}.

For $n>1$, $(\operatorname{ad}y_{-1})^p$ sends $y_{p-1}$ to
$y_{-1}$, whereas every nonzero bracket $[y_i,y_{p-1}]$ has
index at least $p-2$. The bracket with an odd element cannot
give this even vector. Hence the iterate is not inner in $\g$.
The proof of Proposition~\ref{pro:stages} uses the two explicit
power bounds and requires no restricted structure on $\g$.

The sum in Proposition~\ref{pro:stages} gives one expansion in
composition classes. By \eqref{eq:kac},
\[
 [K_0(0)]=[L_0(0)]+[\Pi L_0(-1/2)]=[\Pi K_0(-1/2)].
\]
The ungraded Kac classes are therefore linearly dependent even
when parity is retained. The coefficient in the sum cannot be
interpreted as a unique coordinate in a basis of Kac classes.
Summing the $m_\lambda$ opposite classes of a cover by
\eqref{eq:extensions} or \eqref{eq:primeextensions} and applying
\eqref{eq:kac} recovers $M_{\mathcal A}m_\lambda m_\mu/2$ for
each parity without counting the Kac factors of the covers.
The direct sums in Corollary~\ref{cor:width} require the separate
argument using the degree filtration. Section~\ref{sec:syzygies}
determines precisely when the opposite induction itself admits
a Kac filtration.

\section{A projective line of submodules and quotients}\label{sec:families}

Fix $\mathcal A\in\{A,A'\}$ and let $P$ be the projective cover
of $L=L_0(\lambda)$ with the grading of \eqref{eq:degrees}.
All lines are over $\FF$. The graph construction in
Corollary~\ref{cor:width} gives pairwise incomparable submodules.
To distinguish submodules and quotients up to isomorphism,
we study the automorphisms of $P$. For the orbit description of
quotients of a projective cover with fixed top over a basic
algebra, see \cite[Section 2]{BCH}. We give the lifting and
extension arguments in our categories.

\begin{lem}\label{lem:frob}
The ordinary algebra $\mathcal A$ is Frobenius. In particular,
$P$ is injective as an ordinary module and has a simple socle.
Every nonzero submodule of $P$ contains this socle.
\end{lem}
\begin{proof}\label{pf:frob}
For the restricted case, see \cite[Proposition 2.7]{WZ}.
For both sets of power bounds, filter $\mathcal A$ by word length
in the original even and odd Lie generators, each of length one.
This filtration differs from the auxiliary grading. In the
associated graded algebra, the even generators are central and
the odd generators anticommute and square to zero.
The power bounds for $y_{-1},y_0,y_i$ with $i>0$ are
$q,p,b$, respectively, where $b=q$ for $A$ and $b=p$ for $A'$.
All correction terms in the power relations have strictly
smaller length, including $y_{pi}$ in \eqref{eq:power}.
The tensor product of the resulting truncated polynomial algebra
and the exterior algebra thus maps onto the associated graded
algebra. The bounded PBW bases in Lemma~\ref{lem:pbw} and
Proposition~\ref{pro:base} give equality of dimensions, so the map
is an isomorphism.

Fix an order on the generators. Write $m_\alpha$ for an ordered
PBW monomial and $\omega$ for the tuple of maximal allowed
exponents. Let $\tau$ extract the coefficient of $m_\omega$.
Given $0\ne v=\sum_\alpha d_\alpha m_\alpha$,
choose $\beta$ with $d_\beta\ne0$ and maximal total length $|\beta|$.
In the associated graded algebra, $m_{\omega-\beta}m_\beta$ is
the top monomial up to sign. Every other exponent tuple of the
same length exceeds $\beta$ in some coordinate, so multiplication
by the complementary monomial gives zero in top degree. Shorter
terms and all commutator corrections have length less than
$|\omega|$. Hence
\[
 \tau(m_{\omega-\beta}v)=\pm d_\beta\ne0 .
\]
The embedding $v\mapsto[d\mapsto\tau(dv)]$ of $\mathcal A$ into
its dual $\mathcal A^*$ is an isomorphism by dimension. It is
left linear for $(a\varphi)(d)=\varphi(da)$, proving the
Frobenius property.

For any ordinary left module $Y$, evaluation at $1$ gives
$\Hom_{\mathcal A}(Y,\mathcal A^*)\simeq Y^*$ with inverse
$g\mapsto[y\mapsto(a\mapsto g(ay))]$. Evaluation recovers
$g(y)$, and every module map $f$ satisfies $f(ay)(1)=f(y)(a)$.
Since linear functionals extend from any subspace by completing
a basis, $\mathcal A^*$ is injective. As a summand of a finite
direct sum of copies of $\mathcal A$, the ordinary projective
module $P$ is also injective.

By finite dimensionality, every nonzero submodule contains a
simple submodule. Distinct simple submodules $S_1,S_2$ of $P$
would intersect trivially. By injectivity, the map
$S_1\oplus S_2\to P$ equal to the identity on $S_1$ and zero on
$S_2$ would extend to an endomorphism of $P$ with nonzero kernel
whose powers all fix $S_1$ pointwise. By the proof of
Lemma~\ref{lem:regular}, every endomorphism of $P$ is invertible
or nilpotent since the ordinary module is indecomposable.
Thus the socle, the sum of all simple submodules, is simple
and lies in every nonzero submodule.
\end{proof}

Write $\Hom_{\rm gr}$ and $\End_{\rm gr}$ for even $\mathcal A$-maps
of degree zero. Set
\[
 Q=P/P^{\ge9},\qquad \pi:P\longrightarrow Q,\qquad V=Q_8 .
\]
Every degree-zero endomorphism of $P$ preserves $P^{\ge r}$ for
each $r$, since it preserves the generating homogeneous components.
It therefore acts on $Q$ and on $V$.

\begin{lem}\label{lem:plane}
The image $B$ of $\End_{\rm gr}(P)$ in $\End_{\FF}(V)$ satisfies
\[
 \dim B\le 1+\mathbf 1_{\lambda=-1/2},\qquad
 \dim V=2+\mathbf 1_{q>5}+2\mathbf 1_{\lambda=-1/2}.
\]
There is a two-dimensional subspace $E_0\subseteq V$ on which
every element of $B$ acts by a scalar.
\end{lem}
\begin{proof}\label{pf:plane}
Since $Q$ vanishes in degrees above eight, the image of $P^{\ge8}$
in $Q$ is $\mathcal A V$, with degree-eight component $V$.
By \eqref{eq:degreepiece} and \eqref{eq:primedegreepiece}, this
image is a direct sum of $a_8(P)$ copies of $\mathcal K_\lambda(8)$,
each with a one-dimensional highest degree component.
The dimension of $V$ follows from Corollary~\ref{cor:width}.

The action of $f\in\End_{\rm gr}(P)$ on $V$ is determined by
$\pi f$, since the image of $v=\pi w$ in degree eight is
$\pi f(w)$. Hence $\dim B\le\dim\Hom_{\rm gr}(P,Q)$.
To bound the latter dimension, let $\varepsilon:P\to L$ be the
normalized head map, of degree zero by \eqref{eq:bottom} and
\eqref{eq:degrees}. For a shifted simple module $S$, any nonzero
graded map $P\to S$ is an ordinary surjection with kernel
$\ker\varepsilon$, the unique maximal submodule. The induced
isomorphism $L\to S$ preserves degrees and parity. If
$S\simeq L$ as graded modules, the Hom space has dimension one
since all endomorphisms of $L$ are scalar. Otherwise it vanishes.

All highest degrees in the filtration of $P$ are nonnegative
by \eqref{eq:divide} and \eqref{eq:jointflags}. Thus $Q$ has layers
indexed by $0\le r\le8$, some possibly zero.
The head of $\mathcal K_\lambda(r)$ has highest degree $r$, so it
contributes $L$ only at $r=0$, where $a_0(P)=1$.
Consider the two tails in \eqref{eq:kac}.
If $\lambda+r/2=-1/2$, the tail has highest
degree $r-c<0$. If $\lambda+r/2=0$, the tail has highest degree
$r-1$, so a contribution requires $r=1$ and $\lambda=-1/2$.
These conditions suffice since the two parity changes cancel and
$a_1(P)=1$ in this case. For each exact sequence
$0\to Y\to Z\to T\to0$, the kernel of
$\Hom_{\rm gr}(P,Z)\to\Hom_{\rm gr}(P,T)$ identifies with
$\Hom_{\rm gr}(P,Y)$. Summing the resulting dimension bounds over
the composition factors gives the asserted inequality for $B$.

If $\dim B=1$, all operators are scalar and any plane suffices.
Otherwise $\dim B=2$, $\lambda=-1/2$ and $\dim V\ge4$.
Choose $f$ with nonscalar image. Since $\varepsilon f$ equals
$\alpha\varepsilon$ for some scalar $\alpha$, the endomorphism
$f-\alpha\,\mathrm{id}_P$ has image in the proper submodule
$\ker\varepsilon$ and is nilpotent by Lemma~\ref{lem:regular}.
Its image $N_0$ in $B$ is a nonzero nilpotent, and
$B=\FF\,\mathrm{id}_V+\FF N_0$. Since $N_0^2$ lies in this span,
the minimal polynomial of $N_0$ has degree at most two. Nilpotence
forces it to be $t^2$. Hence
$\operatorname{im}N_0\subseteq\ker N_0$ and
$\dim\ker N_0\ge\lceil\dim V/2\rceil\ge2$.
Any plane $E_0$ in this kernel has the required property.
\end{proof}

\begin{thm}\label{thm:lines}
For either reduction and every $n\ge1$, the projective cover $P$
of $L_0(\lambda)$ with the grading of \eqref{eq:degrees} contains
graded submodules $U_\ell$ indexed by the lines
$\ell\in\mathbb P(E_0)\simeq\mathbb P^1(\FF)$ such that
\begin{equation}\label{eq:lineinterval}
 P^{\ge9}\subsetneq U_\ell\subsetneq P^{\ge8},\qquad
 U_\ell/P^{\ge9}\simeq\mathcal K_\lambda(8).
\end{equation}
For $\ell\ne m$ one has
\[
 U_\ell\not\simeq U_m,\qquad P/U_\ell\not\simeq P/U_m
\]
even as ordinary modules. Within each family, all modules are
indecomposable and have the same graded composition multiplicities.
The assertions also hold for the parity changes of the covers,
with the corresponding parity change in \eqref{eq:lineinterval}.
\end{thm}
\begin{proof}\label{pf:lines}
For each line $\ell\subseteq E_0$, set $U_\ell=\pi^{-1}(\mathcal A\ell)$.
Choose a nonzero vector on $\ell$. In the direct sum of
Lemma~\ref{lem:plane} it has coordinates $\alpha_i v_i$,
where $v_i$ is the highest vector of the $i$th copy of
$K=\mathcal K_\lambda(8)$.
Identify each copy with $K$ so that the highest vectors correspond.
The graded map $v\mapsto(\alpha_i v)_i$ is a split injection.
Projection onto a coordinate with nonzero coefficient followed
by division by that coefficient gives a left inverse. The image
of the injection is $\mathcal A\ell$ since $K$ is cyclic, and
its degree-eight component is $\ell$.
Since $a_8(P)\ge2$, both inclusions in \eqref{eq:lineinterval} are
strict, and the map gives the stated isomorphism. Distinct lines
therefore give incomparable inverse images.

In the graded composition group,
\[
 [U_\ell]_{\rm gr}=[P^{\ge9}]_{\rm gr}+[K]_{\rm gr},\qquad
 [P/U_\ell]_{\rm gr}=[P]_{\rm gr}-[U_\ell]_{\rm gr}.
\]
This group records simple factors with both shifts retained.
Additivity follows by refining graded composition series as in
Section~\ref{sec:prelim}. In particular, the dimensions are
constant within each family.

Since the head $L$ is supported in nonpositive degrees,
$P^{\ge8}\subseteq\ker\varepsilon=\rad P$. Each quotient
$P/U_\ell$ thus has a unique maximal submodule and is
indecomposable. Two nonzero direct summands of $U_\ell$ with
zero intersection would both contain the socle of $P$ by
Lemma~\ref{lem:frob}. This proves ordinary indecomposability
in both cases.

Suppose that an ordinary automorphism $f$ of $P$ carries
$U_\ell$ onto $U_m$ for $\ell\ne m$. Write $f=\sum_d f_d$,
where on $P_j$ we project the values of $f$ onto $P_{j+d}$.
The sum is finite. For homogeneous $a$
of degree $i$ and $w\in P_j$, comparison of the components of
degree $i+j+d$ in $f(aw)=af(w)$ shows that each $f_d$ is an
ordinary module endomorphism. In particular, $f_0$ is even since
the parity on $P_j$ is $j\bmod 2$. The automorphism $f$ preserves
the unique maximal submodule, so $\varepsilon f=\gamma\varepsilon$
for some $\gamma\ne0$. Taking the degree-zero component gives
$\varepsilon f_0=\gamma\varepsilon$. The image of $f_0$ maps onto
the head, so the cover property implies that $f_0$ is surjective
and hence invertible.

Since both submodules are graded, projection on each homogeneous
component gives $f_0(U_\ell)\subseteq U_m$, with equality by
dimension. The induced automorphism of $Q$ therefore sends
the degree-eight line $\ell$ to $m$. By Lemma~\ref{lem:plane},
it acts on $E_0$ by a nonzero scalar, forcing $\ell=m$.

Write $q_\ell:P\to P/U_\ell$ for the projection.
By projectivity, any ordinary isomorphism $g:P/U_\ell\to P/U_m$
lifts to $f:P\to P$ with $q_m f=gq_\ell$. Thus $f(P)+U_m=P$.
Since $U_m\subseteq\rad P$, the image cannot be proper.
The automorphism $f$ identifies the two kernels, giving
$f(U_\ell)=U_m$.

Given an ordinary isomorphism $U_\ell\to U_m$, compose it with
the inclusion into $P$ and extend the composite by injectivity
to $f:P\to P$. A nonzero kernel would contain the socle of $P$,
which lies in $U_\ell$, contradicting injectivity on $U_\ell$.
Again $f$ is an automorphism carrying $U_\ell$ onto $U_m$.
Both kinds of isomorphism therefore force equality of the lines.
Applying $\Pi$ preserves the underlying ordinary modules and all
the inclusions.
\end{proof}

\begin{example}\label{ex:linefive}
Take $p=q=5$, so $A=A'$ and $c=9$. Since $Q=P/P^{\ge9}$
retains only the layers through degree eight,
\eqref{eq:lineinterval} gives
\[
 \dim(P/U_\ell)=10\left(\sum_{r=0}^8 a_r(P)-1\right).
\]
Each Kac summand has dimension ten, and $U_\ell/P^{\ge9}$
accounts for one such summand. The coefficients of $T$ through
degree eight are $1,0,0,1,1,1,1,2,2$, with sum nine.
For $\lambda=0$, the term $t^9$ in $s_\lambda$ does not affect
this sum. For $\lambda=-1/2$, the term $t$ adds the sum through
degree seven, namely seven. Substituting
$\dim P=2000m_\lambda$ from Example~\ref{ex:five} gives
\[
 (\dim U_\ell,\dim(P/U_\ell))=
 \begin{cases}
  (1920,80)&\lambda\text{ typical},\\
  (3920,80)&\lambda=0,\\
  (3850,150)&\lambda=-1/2.
 \end{cases}
\]
For each fixed typical head, the construction thus yields
infinitely many pairwise nonisomorphic indecomposable quotients
of dimension eighty.
\end{example}

\section{Opposite induction and minimal resolutions}\label{sec:syzygies}

For $\mathcal A=A$ or $A'$, abbreviate $W_{\mathcal A}(\eta)$ to
$W(\eta)$ and write $P(\lambda)$ for the corresponding cover
in \eqref{eq:degrees}. Place the even generator of each $W(\eta)$
in degree zero. We first give a graded refinement of
Proposition~\ref{pro:stages} and then determine which $W(\eta)$
admit Kac filtrations.

\begin{pro}\label{pro:gradedclass}
Use $(b,M_{\mathcal A})$ from Proposition~\ref{pro:stages}.
Set $T_{\mathcal A}=T$ for $A$ and $T_{\mathcal A}=T'$ for $A'$,
and put $u_j=[t^j]T_{\mathcal A}(t)$. In the Grothendieck group of
graded supermodules with degree-preserving even maps,
\begin{equation}\label{eq:gradedclass}
 [W(\eta)]_{\rm gr}
   =\sum_{j\ge0}u_j[\mathcal K_\eta(j+c)]_{\rm gr}.
\end{equation}
Forgetting the integer grading gives the uniform sum in
Proposition~\ref{pro:stages}.
\end{pro}
\begin{proof}\label{pf:gradedclass}
For injectivity of the graded character in a triangular
decomposition, see \cite[Proposition 3.19]{BT}. Here graded
dimensions suffice. Consider the full subcategory in which the
component of degree $d$ has weight $\eta+d/2$ and parity $d\bmod 2$.
These conditions pass to graded submodules and quotients.
They hold for $W(\eta)$ by the PBW basis and for each
$\mathcal K_\eta(r)$ by the shifts in its definition.

In a graded simple object of highest degree $r$, any nonzero
vector of degree $r$ generates the object and is annihilated by
the positive generators. Induction gives a graded epimorphism
from $\mathcal K_\eta(r)$. Its single negative string has only
homogeneous tails as submodules, and Proposition~\ref{pro:strings}
identifies its unique simple head. Thus the highest degree $r$
determines the simple object up to isomorphism, including its
parity. Its degree-$r$ component is one-dimensional. In a finite
integral combination of distinct simple classes, take the largest
$r$ occurring with nonzero coefficient. Only this simple class
contributes to the coefficient of $t^r$ in the graded dimension,
which is therefore nonzero. Hence graded dimension is
injective on the Grothendieck group of this subcategory.

By \eqref{eq:products} and \eqref{eq:radix}, the positive PBW
product is $S(t)T_{\mathcal A}(t)$. Since $c=2q-1$, we obtain
\[
 \ch_t W(\eta)=S(t)T_{\mathcal A}(t)
       =\sum_{j\ge0}u_jt^j S(t),\qquad
 \ch_t\mathcal K_\eta(j+c)=\sum_{i=0}^{c}t^{j+c-i}=t^jS(t).
\]
Injectivity gives \eqref{eq:gradedclass}.

The generators $y_2,z_1$ contribute to $T_{\mathcal A}$ the
factor $[b]_{t^4}(1+t^3)$. The residues $4i\bmod 2p$ take
each even value $b/p$ times for $0\le i<b$. Adding three
gives each odd residue equally often. Each monomial from the
remaining factors translates these counts, as does adding $c$.
Thus the total coefficient for each residue of $j+c$ is
$T_{\mathcal A}(1)/(2p)=M_{\mathcal A}/2$, since $S(1)=2q$
and $\dim W(\eta)=D$ or $D'$. The residue uniquely specifies
the weight $\eta+(j+c)/2$ and parity of the inducing line,
and conversely. This proves the final assertion.
\end{proof}

Kac filtrations here use induction from the positive Borel,
allowing both parities and, in the graded case, integer shifts.
For the two directions of filtration for periodic modules over
ordinary restricted Lie algebras, see
Nakano \cite[Theorem 2.4 and the discussion of
$W(1,1)$]{Nak}. For an example of a second syzygy with a weight
shift for $\mathrm{SL}(2)_1T$, see
Farnsteiner \cite[example following Corollary 8.3.4 in the preprint]{Far}.

Write $\Omega Y$ for the kernel of a projective cover of $Y$.
We use degree-preserving even maps unless we explicitly forget
a grading. A projective cover is a surjection from a projective
module with superfluous kernel. Two covers of the same target
lift to one another. Each composite induces the identity on the
target and is surjective by superfluity. In finite dimension both
composites are invertible, so the lifts identify the kernels.
Iterating the construction gives a minimal projective resolution.

\begin{thm}\label{thm:period}
For either reduction, the following conditions are equivalent in
the category of graded supermodules with degree-preserving even maps.
\[
 W(\eta)\text{ is projective},\qquad
 W(\eta)\text{ has a Kac filtration},\qquad
 \eta\notin\{0,1/2\}.
\]
The equivalence persists after forgetting the integer grading
and after forgetting both gradings. At the two exceptional labels,
the graded syzygies satisfy
\begin{equation}\label{eq:partners}
\begin{aligned}
 \Omega W(0)&\simeq(\Pi W(1/2))\langle-c\rangle,\\
 \Omega W(1/2)&\simeq(\Pi W(0))\langle-1\rangle,\\
 \Omega^2 W(\eta)&\simeq W(\eta)\langle-2q\rangle
                         &&(\eta=0,1/2).
\end{aligned}
\end{equation}
For these labels, the least positive period after forgetting
integer degrees is two, whether or not parity is retained.
No positive power of $\Omega$ returns the same graded module
without a degree shift.
\end{thm}
\begin{proof}\label{pf:period}
\emph{Projectivity and the filtration obstruction.}
A graded supermodule that is projective as an ordinary module
is projective for degree-preserving even maps. For such a lifting
problem, average an ordinary lift with the parity operators as in
Theorem~\ref{thm:covers}. On each homogeneous vector, project the
value onto the component of the same degree. The resulting map
is linear over $\mathcal A$ by the component calculation in
Theorem~\ref{thm:lines}. It is even and still lifts the given map
since the other maps have degree zero. Ordinary superfluity of a
graded kernel implies superfluity in each graded category.

If $\eta\notin\{0,1/2\}$, then $\lambda=\eta-1/2$ is typical.
Matching the cyclic generators in \eqref{eq:covers},
\eqref{eq:primecovers} and \eqref{eq:degrees} identifies
$W(\eta)$ with $(\Pi P(\lambda))\langle c\rangle$. It is therefore
projective and inherits a graded Kac filtration by
Proposition~\ref{pro:flags} and Theorem~\ref{thm:comparison}.
Both conclusions persist upon forgetting the gradings.

For the converse, a module with a standard filtration restricts
to a projective module over the negative Borel, as in the
Holmes--Nakano criterion \cite[Lemma 4.3(a),(c)]{BT}.
Each Kac factor is free of rank one over $U_-=\FF[x]/(x^{2q})$ on its highest
vector. After forgetting degrees and parity, the projection onto
each factor splits over $U_-$ by lifting a basis. Induction on
the filtration length gives freeness over $U_-$. By PBW, an
ordinary projective restricts to a projective over $U_-$, hence
is free there by the lifting argument in Proposition~\ref{pro:flags}.
If $W(\eta)$ is projective in a graded category, the surjection
from a finite sum of shifted free modules obtained by choosing
homogeneous generators splits there, giving ordinary projectivity.

Every free $U_-$-module $Y$ satisfies
\begin{equation}\label{eq:freeobstruction}
 \ker(x:Y\to Y)=x^cY.
\end{equation}
On each regular summand the kernel of multiplication
by $x$ is the line spanned by $x^c$. Let $\eta=0$ or $1/2$,
and let $v$ be the inducing generator. Then $xv=0$.
By \eqref{eq:bottom}, sending $v$ to the last vector of $L_0(0)$
or $L_0(-1/2)$, respectively, defines a surjection after
forgetting degrees. In each case the last vector is even, has
weight $\eta$ and is killed by $x$. The same map works over
$A'$ by Proposition~\ref{pro:base}. The target strings have
lengths $1$ and $c$, respectively, so $x^c$ annihilates both.
Since $v$ has nonzero image, $v\notin x^c W(\eta)$.
This contradicts \eqref{eq:freeobstruction} and excludes both
projectivity and a Kac filtration even for the ordinary module.

\emph{The minimal covers.}
With the normalization of \eqref{eq:degrees}, the extensions
\eqref{eq:extensions} and \eqref{eq:primeextensions} take the form
\begin{equation}\label{eq:normalized}
\begin{aligned}
 0&\longrightarrow (\Pi W(1/2))\langle-c\rangle
   \longrightarrow P(0)\longrightarrow W(0)\longrightarrow0,\\
 0&\longrightarrow (\Pi W(0))\langle-1\rangle
   \longrightarrow P(-1/2)\langle c-1\rangle
   \longrightarrow W(1/2)\longrightarrow0 .
\end{aligned}
\end{equation}
In the first row, the generator $\tilde v$ of the cover has
degree zero, and the kernel generator $4y_{-1}^{q-1}x\tilde v$
in \eqref{eq:inverse} has degree $-2(q-1)-1=-c$.
In the second row, the original generator $v$ of $P(-1/2)$
has degree $1-c$, and the kernel generator $xv$ has degree $-c$.
Shifting by $c-1$ gives degree zero for $v$ and degree $-1$
for $xv$. Both kernel generators are odd. The proof of
Theorem~\ref{thm:descent} shows that the two injections split
over $R$ and hence remain injective after reduction.

In each row, the unique ordinary maximal submodule of the middle
term contains the kernel. The sum of the kernel with any proper
submodule still lies in this maximal submodule, so the kernel
is superfluous. By the lifting argument above, both surjections
are covers in all three categories.
This proves the first two syzygy formulas.

\emph{Iteration and minimality of the period.}
Parity reversal and integer shifts are exact equivalences that
preserve projective covers. Reversing parity and shifting the
second cover by $-c$ gives a cover of $\Omega W(0)$ with kernel
$(\Pi^2W(0))\langle-1-c\rangle$. Starting with the other row
interchanges the two shifts. Since $1+c=2q$ and $\Pi^2$ is the
identity, this proves \eqref{eq:partners}.

After forgetting integer degrees, the same covers compute the
syzygies both with and without parity. The two simple heads
have dimensions $1$ and $c$ by Lemma~\ref{lem:opposite} and
the same calculation on generators over $A'$. An odd number
of steps interchanges these dimensions and hence cannot give
an isomorphism. After $2m$ steps the shift is $-2mq$.
For $m>0$, this changes the least degree in which a nonzero
finite-dimensional graded module is supported. The assertions
on the period follow.
\end{proof}

\begin{cor}\label{cor:ext}
Write either row of \eqref{eq:normalized} as
$0\to T\xrightarrow{i} P_*\xrightarrow{d} W\to0$.
In the category of graded supermodules with degree-preserving
even maps,
\[
 \dim_{\FF}\operatorname{Ext}^1_{\rm gr}(W,T)=1 .
\]
The chosen row represents a generator.
\end{cor}
\begin{proof}\label{pf:ext}
By the positive PBW basis, the lowest nonzero component of $T$
is the line spanned by its inducing vector. This line generates
$T$, so $\End_{\rm gr}(T)=\FF$.
Every graded map $r:P_*\to T$ satisfies $ri=0$, since otherwise
rescaling would give a retraction of $i$ and split the sequence.

Given an extension $0\to T\xrightarrow{j} Y\xrightarrow{e} W\to0$,
lift $d$ to $s:P_*\to Y$ by graded projectivity. Since $esi=0$,
there is a unique $a\in\End_{\rm gr}(T)$ with $si=ja$.
Changing the lift adds a map $jr$ and hence leaves $a$ unchanged.
Transporting a lift along an equivalence of extensions also
preserves $a$. Conversely, the map
\[
 (T\oplus P_*)/\{(a(t),-i(t)):t\in T\}\longrightarrow Y,
 \qquad [u,v]\longmapsto j(u)+s(v)
\]
is well defined. To obtain a preimage, first lift the image in
$W$ and then correct by an element of $j(T)$. If the value is
zero, then $d(v)=0$, so $v=i(t)$ and $u=-a(t)$. Thus the map
is an isomorphism. For every $a$, the quotient on the left
defines an extension via $u\mapsto[u,0]$ and $[u,v]\mapsto d(v)$,
with lift $v\mapsto[0,v]$. The assignment of the scalar $a$ to each
extension class is bijective.

In the Baer sum, the pair of lifts takes values in the pullback
over $W$, and addition on the two kernels replaces $(a_1,a_2)$ by
$a_1+a_2$. Pushing out by a scalar multiplies $a$ by that scalar.
The bijection is therefore linear. For the original row, the
identity lift of $P_*$ gives $a=\mathrm{id}_T$, proving the claim.
\end{proof}

\begin{remark}\label{rem:nonminimal}
A two-step complex can already be constructed over the negative
Borel. Set $C_\nu=B^-\otimes_H\FF v_\nu$ with generator $e_\nu$
of degree zero. Induction from the semisimple algebra $H$ gives
a projective module with basis $x^j e_\nu$ for $0\le j\le c$.
In the sequence
\[
 0\longrightarrow\FF v_\eta\langle-2q\rangle
 \longrightarrow(\Pi C_{\eta-1/2})\langle-1\rangle
 \longrightarrow C_\eta\longrightarrow\FF v_\eta
 \longrightarrow0
\]
the middle map sends the shifted generator to $xe_\eta$, which
has the required degree, weight and parity. Its image is the
span of the last $c$ basis vectors and equals the kernel of
the augmentation. Its kernel is spanned by the shifted vector
$x^ce_{\eta-1/2}$, which is even of degree $-1-c$ and weight
$\eta-1/2-c/2=\eta-q=\eta$. Sending the generator of the first
term to this vector gives exactness.

Induction to $\mathcal A$ is exact by PBW and sends $C_\nu$ to
$\mathcal A\otimes_H\FF v_\nu$, a projective module of dimension
$2q\dim W(\nu)$. The resulting complex exists for every $\eta$.
At the exceptional labels, the projective covers in
\eqref{eq:normalized} have dimension $2\dim W(\eta)$.
Their kernels determine the two partners and the least period.
\end{remark}

\Needspace{30\baselineskip}
\section{Conclusion}\label{sec:end}
Theorem~\ref{thm:covers} gives all projective indecomposable
modules for the generalized restricted enveloping algebra of $\Dn$.
The typical covers are parity changes of opposite induced modules.
At the atypical weights $-1/2$ and $0$, the kernels in the nonsplit
extensions of Proposition~\ref{pro:exceptional} are generated by
$xv$ and $4y_{-1}^{q-1}x\tilde v$, respectively.
Theorem~\ref{thm:descent} gives the projective covers over $A'$
by central reduction and shows that both extensions remain nonsplit.

Theorems~\ref{thm:count} and~\ref{thm:cartan} give the Cartan
invariants from the Kac multiplicities. The ordinary entry is
$Mm_\lambda m_\mu$, with half contributed by each parity.
Over $A'$ the corresponding formulas hold with $M$ replaced by
$M'=M(p/q)^{q-2}$ (Theorem~\ref{thm:comparison}). All four
Cartan matrices have rank one over $\mathbb Q$.
Induction in stages gives the same entries
(Proposition~\ref{pro:stages}).

Lemma~\ref{lem:layers} expresses each central layer as a direct
sum of degree shifts of $P'_0(\lambda)$. The generating function
\eqref{eq:jointflags} in Theorem~\ref{thm:comparison} records the
central order and highest degree of every Kac factor.
Corollary~\ref{cor:central} gives
$\mathfrak mP_0(\lambda)\subsetneq\rad P_0(\lambda)$ for all $n$.
For $n>1$ the first positive central layer yields incomparable
submodules of $P_0(\lambda)$.

In the degree filtration, the first repeated Kac summand occurs
in degree four for $\lambda=-1/2$ and in degree seven otherwise
(Corollary~\ref{cor:width}). Neither reduction has a uniserial
indecomposable projective, even for $n=1$. The lines in the two-dimensional
space of Lemma~\ref{lem:plane} parametrize the indecomposable
submodules and quotients of Theorem~\ref{thm:lines}. Within each
family the graded composition multiplicities are constant and
the underlying ordinary modules are pairwise nonisomorphic.

Proposition~\ref{pro:gradedclass} gives a nonnegative expansion
of each graded class $[W(\eta)]_{\rm gr}$ in shifted Kac classes.
By Theorem~\ref{thm:period}, $W(\eta)$ admits a Kac filtration
exactly when it is projective, namely for $\eta\notin\{0,1/2\}$.
For $W(0)$ and $W(1/2)$ the first syzygy exchanges the two
weights and reverses parity. By \eqref{eq:partners}, the second
syzygy shifts degrees by $-2q$. Both modules have least period
two after the integer grading is forgotten. The class of each sequence in \eqref{eq:normalized}
generates the corresponding one-dimensional graded
$\operatorname{Ext}^1$ space (Corollary~\ref{cor:ext}).\label{end:conclusion}

\section*{Declaration of Generative AI Use}

OpenAI's ChatGPT was used to improve the English and organization of the manuscript, assist in exploring computational approaches, check the references, and review the typesetting. The authors independently reviewed the mathematical arguments and take full responsibility for the final version of the manuscript.


\end{document}